\documentclass[12pt]{amsart}
\usepackage{color,graphicx,array, amssymb, amscd,slashed,bm}
\usepackage{comment}
\usepackage{mathrsfs} 
\newtheorem{Theorem}{Theorem}[section]
\newtheorem{Lemma}[Theorem]{Lemma}
\newtheorem{Proposition}[Theorem]{Proposition}
\newtheorem{Corollary}[Theorem]{Corollary}
\theoremstyle{definition}

\theoremstyle{remark}

\newtheorem{Remark}[Theorem]{Remark} 

\numberwithin{equation}{section}
\DeclareFontFamily{OT1}{pzc}{}
\DeclareFontShape{OT1}{pzc}{m}{it}{<-> s * [1.10] pzcmi7t}{}
\DeclareMathAlphabet{\mathpzc}{OT1}{pzc}{m}{it}

\renewcommand{\k}{\kappa}

\newcommand{\R}{\mathbb R}

\newcommand{\C}{\mathbb C}

\newcommand{\SOn}{{\rm SO}^+ (1, n+1)}

\newcommand{\SOo}{{\rm SO}^+ (1,1)}
\newcommand{\SOf}{{\rm SO}^+ (1,3)}
\newcommand{\SOnf}{{\rm SO}(n-2)}
\newcommand{\SOnn}{{\rm SO}(n)}

\newcommand{\Gr}{\operatorname{Gr}_{1,1}}
\newcommand{\Grf}{\operatorname{Gr}_{3,1}}
\newcommand{\hh}{\mathbb{H}}
\newcommand{\hn}{\mathbb{H}^{n}}
\newcommand{\Sn}{\mathbb S^{n}}
\newcommand{\la}{\langle}
\newcommand{\ra}{\rangle}
\newcommand{\SSS}{\mathbb S}
\newcommand{\LL}{\mathbb L}

\newcommand{\Z}{Z}

\newcommand{\Y}{\mathcal Y}
\renewcommand{\P}{\mathcal P}
\newcommand{\V}{\mathcal V}

\newcommand{\Si}{\mathbb{S}^{n-1}_{\infty}}

\newcommand{\di}{\operatorname{diag}}

\renewcommand{\Re}{\operatorname {Re}}
\renewcommand{\Im}{\operatorname {Im}}

\usepackage{amsmath}	

\usepackage{lmodern,mathtools,booktabs}
\renewcommand{\k}{\kappa}

\renewcommand{\P}{\mathcal P}
\usepackage[colorlinks=true,linkcolor=blue,urlcolor=blue,citecolor=blue]{hyperref}
\AtBeginDocument{\renewcommand{\k}{\kappa}\renewcommand{\P}{\mathcal P}}
\providecommand{\HH}{\mathbb H}

\providecommand{\ip}[2]{\langle #1,#2\rangle}

\providecommand{\Span}{\operatorname{span}}
\providecommand{\pr}{\operatorname{pr}}

\providecommand{\diag}{\operatorname{diag}}
\theoremstyle{plain}
\newtheorem{MainTheorem}{Theorem}

\allowdisplaybreaks[1]
\AtBeginDocument{%
  \setlength{\abovedisplayskip}{8pt plus 2pt minus 2pt}%
  \setlength{\belowdisplayskip}{8pt plus 2pt minus 2pt}%
  \setlength{\abovedisplayshortskip}{0pt plus 2pt}%
  \setlength{\belowdisplayshortskip}{5pt plus 2pt minus 2pt}%
}

\usepackage{needspace}
\begin{document}\title[Bj\"orling constructions and reflected Willmore tori]{Bj\"orling constructions for minimal surfaces and reflected Willmore tori}
 \author[S.~Kobayashi]{Shimpei Kobayashi}
 \address{Department of Mathematics, Hokkaido University, 
 Sapporo, 060-0810, Japan}
 \email{shimpei@math.sci.hokudai.ac.jp}
\author{Peng Wang}
\address{School of Mathematics and Statistics, Key Laboratory of Analytical Mathematics and Applications (Ministry of Education), Fujian Key Laboratory of Analytical Mathematics and Applications (FJKLAMA), Fujian Normal University, Fuzhou 350117, P. R. China} \email{netwangpeng@163.com, pengwang@fjnu.edu.cn}

 \thanks{The first named author is partially supported by JSPS
 KAKENHI Grant Numbers JP18K03265, JP22K03304.
 The second named author is supported by the Project 12371052 of NSFC}
 \date{\today}
\pagestyle{plain}

\maketitle

\begin{center} Dedicated to Professor Josef F. Dorfmeister on the occasion of his 80th birthday\end{center}

\begin{abstract}
We treat an ideal-boundary curve of hyperbolic space as an ordinary
curve on a Willmore surface in the M\"obius compactification. This allows us to prescribe
analytic Bj\"orling data there and construct a surface that is smooth
across the boundary and hyperbolic minimal on both sides.
Combining this construction with reflection,
we obtain an explicit infinite sequence of full embedded Willmore tori
in $\mathbb S^4$, each formed by two complete minimal annuli in
$\mathbb H^4$ joined analytically along their ideal boundaries.
Their energies are expressed by complete elliptic integrals and distinguish
them up to M\"obius transformations. We also prove local uniqueness
within the reflected boundary family by transversality. In contrast,
the analytic reflection double of a compactified hyperbolic minimal
annulus cannot be an immersed torus in $\mathbb S^3$.
\end{abstract}

\section*{Introduction}

The classical Bj\"orling problem in Euclidean three-space asks:
given a real analytic curve and a unit normal field along it, does
there exist a unique minimal surface matching both on that curve?
Bj\"orling \cite{B1844} established local existence and uniqueness. Subsequent work has extended the problem
to, for example, constant mean curvature surfaces, elastic surfaces and
spacelike surfaces in Lorentz--Minkowski space \cite{BD,MMN,AGM}. We consider minimal surfaces in
$\mathbb H^n$ and $\mathbb S^n$. Our aim is to describe their
Bj\"orling data in a common conformal setting and, in particular,
to carry this construction to the ideal boundary of hyperbolic space.

The starting point is that minimal surfaces in a space form become
Willmore surfaces under its conformal embedding into the M\"obius
sphere. The loop-group description of Willmore surfaces, including minimal
surfaces in space forms, was developed by H\'elein \cite{Helein};
see also \cite{WangIII}. This brings the problem within the Willmore Bj\"orling
construction of Brander and Wang \cite{BW}. The construction uses
the conformal Gauss map, which assigns the central sphere congruence
to a surface, together with a Lorentzian two-plane lift inside that
congruence. Such lifts provide the link with the loop-group
representation, or Dorfmeister--Pedit--Wu (DPW) method \cite{DPW1998}. We use the
conformal harmonic $\mathbb L$-lifts of \cite{BKW:Gauss}.

At the ideal boundary, the hyperbolic metric is singular. The
M\"obius compactification replaces this singular boundary by an
ordinary hypersphere, so that regular Willmore Cauchy data can be
prescribed there. Two issues remain: the reconstructed surface must
be hyperbolic minimal, and the data must remain regular along the
boundary. In our construction the boundary is an umbilic curve,
where a dual or adjoint surface need not provide a regular
companion. A general conformal harmonic two-plane lift allows us
to prescribe a companion null line and its transverse normal
derivative through this curve.

Our main result, Theorem~\ref{mthm:B}, constructs compact Willmore tori
whose two sides are hyperbolic minimal. We first establish the local
boundary construction and its reflection criterion, which provide the
data used to find these tori.
Represent the two copies of $\mathbb H^n$ as the hemispheres
$p_1>0$ and $p_1<0$ of $\mathbb S^n\subset\mathbb R^{n+1}$, with
hyperbolic metric $g_{\mathbb S^n}/p_1^2$. Their common ideal boundary is
the equator $\Si=\{p\in\mathbb S^n:p_1=0\}$, identified with
$\mathbb S^{n-1}$ by omitting the first coordinate.
The following theorem gives the local construction across this equator.

\begin{MainTheorem}\label{mthm:A}
Let $n\ge3$, let $\beta:I\to\mathbb S^{n-1}\cong\Si$ be a regular real analytic
arc, and let $\mathcal Y,\widehat{\mathcal Y},\mathcal V$ be the boundary data
\eqref{eq:boundarydata}. For every real analytic section $\zeta$ of
$\mathcal V^\perp$ there is a unique germ of real analytic Willmore
immersion across $\beta$, normalized as in Theorem~\ref{thm:data}, with these
boundary data and with $(\widehat Y_v)^\perp=\zeta$ along $\beta$; we call $\zeta$
the transverse datum.
It meets $\Si$ orthogonally and is umbilic along $\beta$, and its two sides are
conformal minimal immersions into $\hn$ with ideal boundary $\beta$. Its
boundary potential is given explicitly by
\eqref{eq:Bboundary}--\eqref{eq:boundarypotential}, and the germ is symmetric
under reflection in $\Si$ if and only if $\zeta=0$.
\end{MainTheorem}

Theorem~\ref{mthm:A} combines Theorems~\ref{thm:main} and~\ref{thm:data}
with Proposition~\ref{prop:equivariance}.
Compared with the Bj\"orling theorem of Brander and Wang
\cite[Theorem~8.7]{BW}, which requires the sphere congruence and the
companion line as part of the data, Theorem~\ref{mthm:A} constructs these
data from the boundary curve alone. It identifies the remaining
freedom as the single transverse datum $\zeta$, shows that every choice of
$\zeta$ gives hyperbolic minimal surfaces on both sides, and gives the DPW
potential in closed form.

The geometric criterion is that every value of the conformal Gauss map
contains the constant spacelike direction representing the sphere at infinity.
Orthogonal intersection and the umbilic condition make the Gauss map
and its reflection agree to first order along the boundary.
Uniqueness for the analytic Cauchy problem for harmonic maps preserves
this agreement, forcing that direction to lie in every value of the
conformal Gauss map.
Away from the sphere at infinity, this is equivalent to hyperbolic minimality.

These general existence and uniqueness statements concern germs along analytic arcs. Global
existence and regularity for complete surfaces with prescribed
ideal boundary belong to the asymptotic Plateau theory
\cite{Anderson1982,HardtLin1987,Lin1989Graphs,Lin2012Erratum}.
Our purpose is to describe the finite boundary data and their local
reconstruction explicitly in the Willmore representation.

In dimension three, the transverse datum has a classical meaning.
In the upper half-space normalization of Section~\ref{sec:cubic-boundary},
$\zeta=3u_3\varPsi$, where $u_3$ is the cubic boundary coefficient of the
minimal surface \cite{AM2010} and $\varPsi$ is the unit conformal normal
defined there (Proposition~\ref{prop:zeta-cubic}). Thus the germ is
symmetric under reflection in the sphere at infinity if and only if
$u_3=0$, and the Alexakis--Mazzeo first-variation formula for
renormalized area can be written in terms of the Bj\"orling datum.

We now state the main result. Starting with Theorem~\ref{mthm:A}, we
prescribe boundary curves with rotation frequencies $1$ and $2$ and
set $\zeta=0$ to obtain reflection at the first boundary. Numerical
exploration locates a second boundary with the same reflection condition.
This leads to an exact formula, which extends to every integer frequency
$k\ge2$ and gives the tori below. Existence and transversality are
then proved analytically.
\par\nopagebreak
Here $K$ and $E$ denote the complete elliptic integrals of the first
and second kinds, with parameter $m$:\nopagebreak
\[
 K(m)=\int_0^{\pi/2}\frac{d\theta}{\sqrt{1-m\sin^2\theta}},\qquad
 E(m)=\int_0^{\pi/2}\sqrt{1-m\sin^2\theta}\,d\theta,
 \quad 0\le m<1.
\]

\begin{MainTheorem}\label{mthm:B}
For each integer $k\ge2$, the map $f_k$ in \eqref{eq:reflected-torus} is a
real analytic embedded Willmore torus in $\mathbb S^4$ that is contained in
no round $\mathbb S^3$ and is not superconformal. The two parts where its
first coordinate is positive or negative are complete minimal annuli in the
two hyperbolic hemispheres, interchanged by reflection in the sphere at
infinity. Its Willmore energy is
\[
 \mathcal W(f_k)=4\pi\Bigl\{2kE(k^{-2})-\frac{k^2-1}{k}K(k^{-2})\Bigr\},
\]
which is strictly increasing in $k$. In particular, the tori $f_k$ are
pairwise M\"obius inequivalent. Within the boundary family
\[
 \beta_{r,k}(t)=(r\cos t,r\sin t,\sqrt{1-r^2}\cos kt,\sqrt{1-r^2}\sin kt),
 \qquad 0<r<1,
\]
with $\zeta=0$, the member $r=r_k=k/\sqrt{k^2+1}$, which gives $f_k$, is
locally the unique one with a reflecting second boundary; the reflection
condition there is transverse in $r$.
\end{MainTheorem}

Theorem~\ref{mthm:B} is proved in Proposition~\ref{prop:reflected-torus},
Corollary~\ref{coro:torus-energy}, and Proposition~\ref{prop:transversality}.
The reflection criterion also gives a dimension-dependent obstruction:
Proposition~\ref{prop:no-reflected-S3} shows that a hyperbolic minimal
annulus cannot close by reflection to a real analytic immersed torus
in $\mathbb S^3$.

\noindent\textbf{Relation to known Willmore tori.}
The tori $f_k$ are $\mathbb S^1$-equivariant: the translation $t\mapsto t+\tau$
acts on $\mathbb S^4\subset\mathbb R^5$ by
$\operatorname{diag}(1,R_\tau,R_{k\tau})$, where $R_\tau$ is the rotation
by $\tau$ in a coordinate plane. The construction of Willmore tori in
spheres is a classical problem. In $\mathbb S^3$, known examples include
the tori of Babich and Bobenko built from minimal surfaces in
$\mathbb H^3$ \cite{Ba-Bo}, the Willmore Hopf tori of Pinkall
\cite{Pinkall1985}, and the $\mathbb S^1$-equivariant Willmore tori of Ferus and
Pedit \cite{FerusPedit1990}; equivariant constrained Willmore tori in
$\mathbb S^3$ are classified by the genus of their spectral curve in
\cite{Heller2014}. The tori $f_k$ are higher-dimensional analogues of the
Babich--Bobenko tori. In $\mathbb S^4$, Bohle showed that constrained Willmore
tori which are not Euclidean minimal with planar ends are of finite type
or of holomorphic type, so that they can be described by methods of
complex algebraic geometry \cite{Bohle2010}. In the loop-group framework,
Dorfmeister and Wang list the description of Willmore tori in
$\mathbb S^n$, and in particular the determination of the potentials of all
$\mathbb S^1$-equivariant Willmore tori in $\mathbb S^3$ and $\mathbb S^4$, as open
problems \cite[Section 10.1]{DoWaSurvey}; equivariant Willmore cylinders
are studied in \cite{DoWaEquiv}.
The tori $f_k$ are not M\"obius equivalent to known explicit examples
in $\mathbb S^4$: their umbilic boundary curves exclude homogeneous tori
(Section~\ref{sec:reflected-torus}); they are non-superconformal, unlike the
isotropic examples of Wang--Wang \cite[Section 5]{Wang-Sn}; and they are
not minimal for the round metric, unlike the $\mathbb S^1$-equivariant
minimal tori in $\mathbb S^4$ of Ferus and Pedit \cite{FerusPedit1990}.
They thus form an explicit infinite family of full, embedded,
non-superconformal $\mathbb S^1$-equivariant Willmore tori in $\mathbb S^4$
with energies in closed form. They are obtained from
the Bj\"orling construction at the ideal boundary rather than from
spectral data; near each reflecting boundary curve, $f_k$ is given by
the explicit boundary potential \eqref{eq:Bboundary}. We do not determine their spectral curves in the sense of
\cite{Bohle2010}.

We also treat interior Bj\"orling data in both space forms, including
umbilics and totally geodesic solutions.
Section~\ref{sc:pre} fixes the light-cone model and recalls the Willmore
Bj\"orling theorem with its boundary potential.
Sections~\ref{sc:Mini} and~\ref{sc:Bjorling} give the space-form formulation
and the Bj\"orling constructions. Section~\ref{sc:Ex} presents examples,
and Section~\ref{sec:reflected-torus} studies the reflected Willmore tori.
Appendix~\ref{app:DPW} fixes our conventions for the conformal Gauss
map, the adapted and extended frames and the DPW construction, and proves
an immersion criterion (Proposition~\ref{prop:immersion}).

\section{\texorpdfstring{Willmore surfaces in $\mathbb S^n$ and the Bj\"orling problem}{Willmore surfaces in Sn and the Bjoerling problem}}\label{sc:pre}
This section fixes the light-cone model and recalls the Willmore
Bj\"orling theorem of \cite{BW} with its boundary potential. The
definitions of the frames and the DPW construction used here are given
in Appendix~\ref{app:DPW}.

\subsection{The light-cone model and notation}\label{sbsc:notation}
 Let $\mathbb R^{n+1,1}$ be the Minkowski space with the inner product
 $\langle v,w\rangle=-v_0w_0+\sum_{j=1}^{n+1}v_jw_j$, and let
 \[
 \mathcal C_+^{n+1}= \left\{ v \in \mathbb R^{n+1, 1} \mid \langle v, v\rangle=0, \, v_0>0 \right\}
 \]
 be the \textit{forward light cone}.
 We use the M\"obius model \cite{Bl}
 $\mathbb S^n \cong \mathbb P (\mathcal C_+^{n+1})$, $x \leftrightarrow [(1, x)]$,
 on which $\SOn$ acts by M\"obius transformations.
 We also use the Grassmannians of Lorentzian $4$-planes and Lorentzian
 $2$-planes in $\mathbb R^{n+1,1}$:
  \begin{align*}
 \Grf &= \SOn /( \SOf \times \SOnf), \\
 \Gr&= \SOn /( \SOo \times \SOnn).
  \end{align*}

 For a conformal immersion $y:M\to\mathbb S^n$ we use the following
 objects from Appendix~\ref{app:DPW}: the canonical lift $Y$, the
 structure equations \eqref{eq:structure}, the conformal Gauss map $V$, and
 a companion $\widehat Y$ written as in \eqref{eq:Yhat}, where $\mu$ solves
 the Riccati equation \eqref{eq:Riccati}, so that $Z=[Y\wedge\widehat Y]$ is
 a conformal $\LL$-lift (Section~\ref{sbsc:conformal}); the adapted frame
 \eqref{eq:adaptedframe} with its coefficients $\mu$, $\rho$, $\gamma_j$,
 $k_j$, $d_{ij}$ (Section~\ref{sbsc:frame}); and the DPW construction with
 the reconstruction formula \eqref{eq:reconstruction}
 (Sections~\ref{sbsc:extended} and~\ref{sbsc:DPW}).

\subsection{The Bj\"orling problem for Willmore surfaces}\label{sbsc:Bjorling}

  The Bj\"orling problem for Willmore surfaces in $\mathbb S^n$ can be
  stated as follows.
 \begin{Theorem}[Theorem 8.7 in \cite{BW}]\label{thm-Bjorling-h0}
 Let $[\mathcal Y] : I \to \mathbb S^n =\mathbb P(\mathcal C_+^{n+1})$, $\mathcal V: I  \to \Grf, 
 \mathcal Z : I \to \Gr$ be real analytic maps
 such that $[\mathcal Y] \in \mathcal Z \subset \mathcal V$ holds.
 Moreover, assume the following statements$:$ 
\begin{enumerate}
 \item[(a)]  $\Y$ is parametrized by arc-length, that is, $\langle \Y_u,\Y_u\rangle=1$,
 and $[\Y]$ is an enveloping curve of $\V$.
\item[(b)] There exists a real analytic map $\widehat{\Y}: I \to \mathcal C_+^{n+1}$
such that $\mathcal Z = [\Y \wedge \widehat{\Y}]$ and $\langle \mathcal Y, \widehat{\mathcal Y} \rangle=-1$.
 \item[(c)]There exists a real analytic map $\widehat \P^{-}: I \to \mathbb R^{n+1, 1}$ perpendicular to $\V$.
\end{enumerate}

 Then there exists a simply connected open subset $\Sigma$ 
 containing $I$ and 
 a unique Willmore germ $y = [Y]: \Sigma \to \mathbb S^n$ with 
 its conformal harmonic $\LL$-lift $Z : \Sigma  \to \Gr$.
  Furthermore, by taking a map $\widehat Y$ such that $Z= [Y \wedge \widehat Y]$
 holds and the complex coordinate $z= u +\sqrt{-1}v$ on $\Sigma$, 
 the following properties hold$:$
\begin{enumerate}
 \item The canonical lift $Y$ of $y$ satisfies $Y|_{I} = \Y$.
 \item The map $\widehat Y$ satisfies $\widehat Y|_{I} =\widehat{\Y}$, $\partial_v \widehat Y|_{I} = \widehat {\P}^{-}$  modulo $V$.
 \item The conformal Gauss map $V$ of $y$ satisfies $V|_{I} = \V$.
\end{enumerate}
\end{Theorem}
 More explicitly, the sphere congruence $\V$ in Theorem \ref{thm-Bjorling-h0}
 can be determined from the 
 following Frenet frame type equation for the parameter $u \in I:$
 Let us denote $\V$ by 
 \begin{equation}\label{eq:repV}
\V = [\Y \wedge \widehat{\Y} \wedge \P^+ \wedge \P^-]: I 
 \to \Grf,      
 \end{equation}
 where $\P^{\pm}$ denote real analytic maps
 into the de Sitter space $\mathbb S^{n,1}=\{v\in\R^{n+1,1}\mid\langle v,v\rangle=1\}$ such that 
 \[
 \P^{+} = \Y_{u}\quad\mbox{mod $\Y$}, \quad 
\{\P^{+}, \P^{-}\} \perp \{\Y, \widehat {\Y}\}\quad \mbox{and $\P^{+}\perp \P^{-}$}. 
 \]
Complete the vectors by an analytic orthonormal normal frame
$\varPsi_1,\ldots,\varPsi_{n-2}$ in $\mathcal V^\perp$.
Its structure equations are as follows.\footnote{The coefficient scaling
is the one of Proposition~\ref{Pp:Movingframe}; it differs from that in \cite{BW}.}
\par
\begingroup\small
\begin{equation}\label{eq:FS}
\left\{
\begin{array}{l}
 \partial_u \mathcal Y  = - \mu_1 \mathcal Y + \mathcal {P}^+, \\[0.1cm]
 \partial_u \widehat {\mathcal Y}  =\mu_1 \widehat{\mathcal Y}+ \rho_1 \mathcal P^+ + \rho_2 \mathcal P^- +\sum_{j=1}^{n-2}\gamma_{j1} \varPsi_j, \\[0.1cm]
 \partial_u \mathcal P^+  = \mu_2 \mathcal P^- + \sum_{j=1}^{n-2} k_{j1}  \varPsi_j + \widehat{\mathcal Y}  + \rho_1 \mathcal Y, \\[0.1cm]
 \partial_u \mathcal P^-  =  -\mu_2 \mathcal P^+ -  \sum_{j=1}^{n-2} k_{j2} \varPsi_{j} + \rho_2 \mathcal Y, \\[0.1cm]
 \partial_u \varPsi_i  =  \sum_{j=1}^{n-2} d_{ji1}  \varPsi_{j} - k_{i1}\mathcal P^+ +k_{i2}\mathcal P^- + \gamma_{i1} \mathcal Y, \quad (1 \leq i \leq n-2),
\end{array}
\right.
\end{equation}
\endgroup
 where the functions $\mu_k, \rho_k,
 \gamma_{ik}, k_{ik}\, (i=1, \dots, n-2, k=1,2)$ and 
 $d_{ij1} \, (i, j=1, \dots, n-2)$ 
  are given real-valued analytic  functions parameterized by $u \in I$.
  Note that we choose 
 \[
 d_1 = (d_{ij1})_{1\leq i, j\leq n-2} \in \mathfrak {so}(n-2). \]
 Moreover, the function $\gamma_{i2}$ is given by
 \[
 \gamma_{i2}=-\langle \widehat{\P}^{-},\varPsi_i\rangle.
 \]

\begin{Corollary}\label{coro:umbilic}
 Retain the assumptions in {\rm Theorem \ref{thm-Bjorling-h0}} and take $\V$ as in \eqref{eq:repV}.
 Then $\Y : I \to \mathbb R^{n+1,1}$ is an umbilic curve of 
 the resulting Willmore surface $y = [Y]$ parameterized by $u\in I$ 
 if and only if  $\partial_u \P^+$ and $\partial_u \P^-$ are contained in $\operatorname{span}\{\P^+, \P^-, \Y, \widehat{\Y} \}$, that is, 
 $k_{j\ell}=0 \; (j =1, \dots, n-2, \ell=1, 2)$ in \eqref{eq:FS}.
\end{Corollary}

\noindent\textbf{The boundary potential for the Bj\"orling data.}
We now write down the boundary potential corresponding to the
Frenet data in \eqref{eq:FS}, using the DPW construction of
Theorem~\ref{thm:DPW} and Remark~\ref{rm:potential}~(2).
Define the boundary frame along $I$ by
\[
  \mathcal F = 
\left(
 \frac1{\sqrt{2}}(\Y + \widehat{\Y}), 
 \frac1{\sqrt{2}}(-\Y + \widehat{\Y}), \P^+, \P^-, 
 \varPsi_1, \dots, \varPsi_{n-2}
\right)\in \SOn.
\]
The initial frame is $\left.\mathcal F\right|_{u=u_0}$, with $u_0\in I$. Its Maurer--Cartan form 
\[
\mathcal F^{-1} \partial_u \mathcal F = \begin{pmatrix} \mathcal A & \widetilde {\mathcal B}^{\sharp} \\ \widetilde{\mathcal B} & \mathcal {C}\end{pmatrix},
\]
has the following explicit form:
\begin{align}\label{eq:A0}
 \mathcal A &=  \begin{pmatrix}
 0 & \mu_1\\ \mu_1 & 0
 \end{pmatrix} ,\\
\label{eq:B0}
 \widetilde{\mathcal B} &= \frac1{\sqrt{2}} 
  \begin{pmatrix}
  \tilde \rho^+  &  \tilde \rho^-  \\
 \gamma_{\mathrm R}& \gamma_{\mathrm R} 
\end{pmatrix}, \quad \quad 
\tilde \rho^{\pm} =  \begin{pmatrix} \rho_1 \pm 1 \\ \rho_2 \end{pmatrix}, \quad 
\gamma_{\mathrm R}  = \begin{pmatrix} \gamma_{11} \\ \vdots \\ \gamma_{(n-2)1} \end{pmatrix},\\
 \label{eq:C0}
 \mathcal C &=  
  \begin{pmatrix}
 0 & -\mu_2 & - k_{\mathrm R}^T \\
\mu_2 & 0 &k_{\mathrm I}^T \\
 k_{\mathrm R}  & - k_{\mathrm I} & d_1 
\end{pmatrix}, \quad 
d_1 = (d_{ij1}).
\end{align}
\enlargethispage{2\baselineskip}
Here $k_{\mathrm R}=(k_{11},\ldots,k_{(n-2)1})^T$ and
$k_{\mathrm I}=(k_{12},\ldots,k_{(n-2)2})^T$.
\begin{Theorem}[Boundary potential]\label{thm:boundary-potential}
For the Frenet data above, the boundary potential
\begin{equation}\label{eq:boundarypot}
\eta =\lambda^{-1} \eta_{-1} + 
\eta_{0}+ \lambda \eta_{1}
\end{equation}
is defined by  $\eta_{1}(z) = \overline{\eta_{-1}(\bar z)}$  and
\begin{equation}\label{eq:boundarypot2}
 \eta_{-1}(z) = \begin{pmatrix} O_2 & \mathcal B^{\sharp}(z) \\ \mathcal B(z) & O_n\end{pmatrix} dz,
 \quad 
\eta_{0}(z) = \begin{pmatrix} \mathcal A(z) & 0  \\ 0 & \mathcal C(z)\end{pmatrix}d z,
\end{equation} 
 where $\mathcal A (z)$ and $\mathcal C (z)$  are respectively the unique holomorphic extensions 
 of $\mathcal A(u)$ and $\mathcal C(u)$ such that $\mathcal A(z) = \overline{\mathcal A(\bar z)}$ and 
 $ \mathcal C(z) = \overline{\mathcal C(\bar z)}$ hold. Moreover, $\mathcal B (z)$ is chosen as
\begin{equation}\label{eq:boundarypot3}
  \mathcal B = \frac1{2\sqrt{2}}
  \begin{pmatrix}
  \rho^+  &  \rho^-  \\
 \gamma & \gamma
\end{pmatrix}, \quad \quad 
 \rho^{\pm} =  (\rho \pm 1) \begin{pmatrix} 1  \\ -\sqrt{-1}\end{pmatrix}, \quad 
\gamma  = \begin{pmatrix} \gamma_{1} \\ \vdots \\ \gamma_{n-2}\end{pmatrix},
 \end{equation}
 where $\rho = \rho_1 +  \sqrt{-1}\rho_2$ and $\gamma_{j} = \gamma_{j1} + \sqrt{-1}\gamma_{j2}$.
 Then the DPW reconstruction from $\eta$, with initial frame
 $\mathcal F|_{u=u_0}$ as in Remark~\ref{rm:potential}~{\rm(2)}, yields the unique
 Willmore germ of Theorem~\ref{thm-Bjorling-h0} with $Y|_I=\mathcal Y$,
 $V|_I=\mathcal V$ and $\partial_v\widehat Y|_I\equiv\widehat{\mathcal P}^-$ modulo $V$.
\end{Theorem}  
\begin{proof}
On the real interval, $\mathcal B+\overline{\mathcal B}
=\widetilde{\mathcal B}$, so at $\lambda=1$ the frame equation
is exactly \eqref{eq:FS}. Moreover,
$\mathcal B^T\mathcal B=(\gamma^T\gamma/8)J_2$.
The real-axis potential is a real loop for $|\lambda|=1$; its
solution $F_{\mathrm{hol}}$ with initial value $I$ lies in the real twisted loop
group there. Its Iwasawa factorization has $W_+=I$, and multiplication
of its real factor by the displayed initial frame recovers the
prescribed geometric frame. The DPW converse gives the Willmore germ, and
along $I$ the normal component is
$\widehat Y_z^\perp|_{I}=\frac12\sum_j\gamma_j\varPsi_j$.
Consequently
$\widehat Y_v^\perp|_{I}=-\sum_j\Im(\gamma_j)\varPsi_j
=\widehat{\mathcal P}^{-}$.
The reconstruction formula \eqref{eq:reconstruction} gives $Y|_I=\mathcal Y$ and recovers
$\mathcal V$ as the conformal Gauss map along $I$.
Since
\[
 \mathcal B(1,-1)^T=\frac1{\sqrt2}(1,-\sqrt{-1},0,\ldots,0)^T\ne0,
\]
Proposition~\ref{prop:immersion} gives immersion throughout this local domain.
Uniqueness with these prescribed data follows from
Theorem~\ref{thm-Bjorling-h0}.
\end{proof}

Along $I$, the real coefficients in \eqref{eq:FS} are the real and imaginary
parts of the corresponding complex quantities of the adapted frame in
Proposition~\ref{Pp:Movingframe}: $\mu_1=\Re\mu$, $\mu_2=\Im\mu$, and similarly for $\rho$, $\gamma_j$ and $k_j$.
Thus $k|_I=k_{\mathrm R}+\sqrt{-1}\,k_{\mathrm I}$, where $k$ is the complex coefficient vector in \eqref{eq:C}.
For the normal connection, the prescribed boundary coefficients are
$d_{ij1}=\Re(d_{ij})|_I$. The imaginary parts of $d_{ij}$ describe the
transverse normal-frame connection and are not additional prescribed
boundary data.

\section{Minimal surfaces in space forms as Willmore surfaces}\label{sc:Mini}

 It is known that the space forms $\mathbb R^n, \mathbb S^n$ and $\mathbb H^n$
 can be realized as intersections of affine hyperplanes in $\mathbb R^{n+1, 1}$ with 
 the forward light cone $\mathcal C^{n+1}_+$:  Let us take the standard basis vectors $e_0$ and $e_1$ 
 in $\R^{n+1, 1}$ as
\begin{equation}\label{eq:e0e1}
 e_0=(1,0,0,\dots,0)^T\in\R^{n+1, 1}\quad\mbox{and}\quad e_1=(0,1,0,\dots,0)^T \in\R^{n+1, 1}.
 \end{equation}
With the Lorentz product of signature $(-,+,\ldots,+)$, the unit-curvature
space forms and the Euclidean model are the following affine sections:
\[
 \begin{split}
 \mathcal M(1)&=\mathcal C_+^{n+1}\cap\{Y:\langle e_0,Y\rangle=-1\},\\
 \mathcal M(0)&=\mathcal C_+^{n+1}\cap\{Y:\langle e_0+e_1,Y\rangle=-1\},\\
 \mathcal M(-1)&=\mathcal C_+^{n+1}\cap\{Y:\langle e_1,Y\rangle=1\}.
 \end{split}
\]
The metrics induced by the Lorentz product give, respectively,
$\mathbb S^n$, $\mathbb R^n$ and $\mathbb H^n$.
The signs are fixed by the future light cone: the pairing with $e_0$
is negative, and so is the pairing with $e_0+e_1$ on the Euclidean chart.
 For $c = 1$ (resp. $c=-1$),
 the isometry group $\operatorname{SO}(n+1)$ of $\mathbb S^n$ (resp. $\operatorname{SO}^{+}(1, n)$ of $\mathbb H^n$)
 is realized as the subgroup of $\SOn$ fixing $e_c = e_0$ (resp. $e_c=e_1$):
 \begin{align}
 \label{eq:Ssub}
\widehat{\operatorname{SO}}(n+1) &= \left\{
 \begin{pmatrix} 1 & 0 \\
 0 & A
 \end{pmatrix} \mid 
 A \in\operatorname{SO}(n+1)
 \right\}, \\
 \label{eq:Hsub}
 \widehat{\operatorname{SO}}^+(1,n) &= \left\{
 \begin{pmatrix} a & 0 & c  \\
 0 & 1 & 0 \\
 b & 0 & A
 \end{pmatrix} \mid a \in \R,  b, c^T \in \R^n,  A \in M(n),
 \begin{pmatrix} a & c  \\
 b & A
 \end{pmatrix} \in\operatorname{SO}^+(1, n)
 \right\}.
\intertext{
 Moreover, for $c=0$, the Euclidean motion group $\operatorname{SO}(n) \ltimes \R^n $
 is realized as the subgroup of $\SOn$ fixing $e_c=e_0+e_1$:
 }
  \label{eq:Rsub}
  \widehat{\operatorname{SO}}(n) \ltimes \R^n &= \left\{
 \begin{pmatrix} 1+ \frac12 |a|^2& -\frac12 |a|^2 &  a^T A \\
 \frac12 |a|^2 & 1 - \frac12 |a|^2& a^T A \\
 a &- a & A 
 \end{pmatrix} \mid  a \in \R^n,
 A \in\operatorname{SO}(n)
 \right\}.
 \end{align}
\subsection{\texorpdfstring{Conformal embeddings of $\mathbb S^n$, $\mathbb R^n$ and $\hh^n$}{Conformal embeddings of the space forms}}\label{sbsc:conformalHn}
 Recall that the $n$-dimensional sphere $\mathbb S^n = \mathcal M(c=1)$
 can be realized in 
 $\mathcal C_+^{n+1}$ as follows: Let
\begin{equation}\label{eq:conformalSn}
 \tau_{c} (y) = \left( 1, y \right) \in \mathcal C_+^{n+1}
\end{equation}
 for all $y \in\mathbb S^{n}$ as discussed in Section \ref{sbsc:notation}.
 The $n$-dimensional Euclidean space $\mathbb R^n= \mathcal M(c)$ with $c=0$ 
can be similarly embedded into 
 $\mathcal C_+^{n+1}$ as follows:
\begin{equation}\label{eq:conformalRn}
 \tau_c (x) = \left( \frac{1+ \la x, x\ra}2, \frac{\la x, x\ra-1}2, x\right) \in \mathcal C_+^{n+1}
\end{equation}
 for all $x=(x_1,\dots,x_{n})\in\mathbb R^{n}$.
 To consider conformal embeddings of $\mathbb H^n$, 
 we recall that the $n$-dimensional hyperbolic space $\hh^{n}:$
\begin{equation}\label{eq-hn-def}
\hh^{n}=\left\{x\in\R^{n, 1}\mid\la x,x\ra=-x_0^2+\sum_{i=1}^n x_i^2= -1, \, x_0>0 \right\}.
\end{equation}
 Since we want to translate the surface theory of $\hn$ into both $\Sn$ 
 and the light-cone model, we need to consider two expressions of surfaces in $\hn$.

 The conformal embedding $\iota:\hh^{n}\rightarrow \SSS^{n}$ is defined by 
\begin{equation}\label{eq-conf-H}
\iota(x)
 =y=\left(   \frac{1}{x_0},\frac{x_1}{x_0} , \dots, \frac{x_{n}}{x_0}
\right)\in \mathbb S^n \mbox{ for all $x=(x_0,\dots,x_{n})\in\hh^{n}$.}
\end{equation}
 So the sphere at infinity $\Si $ of $\hh^{n}$ in $\SSS^{n}$ is
\begin{equation}\label{eq-bdy-H}
 \Si :=\left\{y=(y_0,\dots,y_{n})\in\SSS^{n} \mid y_0=0\right\}.
\end{equation}
Thus a surface $x$ in $\hh^{n}$ can also be viewed as the surface 
$y=\iota (x)$ in $\Sn$.

 We further lift a surface in $\hn= \mathcal M(c)$ with $c=-1$ 
  into the forward light-cone $\mathcal C_+^{n+1}$
 as follows:
\begin{equation}\label{eq-hn-lightcone-1}
\tau_c(x)= (x_0,1,x_1,\dots,x_{n}) \in 
 \mathcal C_+^{n+1},
\end{equation}
Since $\tau_{-1}(x)=x_0(1,\iota(x))$, its projectivization satisfies
$[\tau_{-1}(x)]=[(1,\iota(x))]$. It therefore represents the embedding
\eqref{eq-conf-H} under $\mathbb S^n\cong\mathbb P(\mathcal C_+^{n+1})$.
 The complement $\Sn\setminus\Si$ consists of the two open hemispheres $y_0>0$ and
 $y_0<0$. The map $\iota$ identifies $\hn$ with the first; composing with the
 reflection $y_0\mapsto-y_0$, which is the Lorentz reflection in $e_1^\perp$ on
 $\mathcal C_+^{n+1}$, identifies $\hn$ with the second. In the light-cone model,
 $\Si=\{[Y]\mid \ip{Y}{e_1}=0\}$.

Finally we define the map $\tau_{c}^{p}$ as
\begin{align}\label{eq-hn-lightcone-2}
\tau_{c}^{p}(x)&:
=
\left\{
\begin{array}{l}
(x_0,0,x_1,\dots,x_{n})
 =\tau_c(x)-e_1 \quad \mbox{for $x \in \mathbb H^n$ and $c=-1$}   \\
(0, x_0,x_1,\dots,x_{n})
 =\tau_c(x)-e_0 \quad \mbox{for $x \in \mathbb S^n$ and $c=1$}
\end{array}
 \right. .
\end{align}

\subsection{Minimal immersions and normalized companion lifts}\label{sbsc:conformalRn}

Use the Lorentz product of signature $(-,+,\ldots,+)$ on $\R^{n+1,1}$.
Let $c\in\{1,-1\}$ and let $e_c$ be constant with $\ip{e_c}{e_c}=-c$.
The space form is represented by $x\in e_c^\perp$ with $\ip{x}{x}=c$;
in the hyperbolic case choose the future sheet. Put
\[
 \tilde x=x+e_c,\qquad |dx|^2=e^{2\omega}|dz|^2,\qquad Y=e^{-\omega}\tilde x.
\]
For the sphere, $e_c=e_0$; for hyperbolic space, $e_c=e_1$. Equivalently, $x$ denotes its linear image $\tau_c^p(x)$ in $e_c^\perp$ and $\tilde x=\tau_c(x)$.

\begin{Proposition}\label{sf:prop:formulas}
For a conformal minimal immersion the following identities hold
\begin{align}
 x_{z\bar z}&=-\frac c2 e^{2\omega}x, \label{sf:eq:harmonic}\\
 Y_z&=-\omega_zY+e^{-\omega}x_z,\\
 Y_{z\bar z}&=-(\omega_{z\bar z}+|\omega_z|^2)Y
       -\omega_zY_{\bar z}-\omega_{\bar z}Y_z-\frac c2e^\omega x,\\
 Y_{zz}&=-(\omega_{zz}-\omega_z^2)Y
       +e^{-\omega}(x_{zz}-2\omega_zx_z).\label{sf:eq:Yzz}
\end{align}
In particular,
\begin{equation}\label{eq:SHmini}
 s=2(\omega_{zz}-\omega_z^2),\qquad
 \kappa=e^{-\omega}(x_{zz}-2\omega_zx_z).
\end{equation}

The unique null vector $N\in V$ satisfying $\ip{N}{Y}=-1$ and
$N\perp Y_z,Y_{\bar z}$ is
\begin{equation}\label{sf:eq:N}
 N=-ce^\omega x-2\omega_{\bar z}e^{-\omega}x_z
       -2\omega_ze^{-\omega}x_{\bar z}
       +\left(2|\omega_z|^2+\frac c2e^{2\omega}\right)Y.
\end{equation}

For any solution of $\mu_z-\mu^2/2-s=0$, the associated companion $\widehat Y$ is given
by \eqref{eq:Yhat}.
The particular solution $\mu=2\omega_z$ gives
\begin{equation}\label{sf:eq:dual}
 \widehat Y=\frac c2e^\omega(-x+e_c),\qquad
 2D_{\bar z}\kappa+\bar\mu\kappa=0.
\end{equation}

\end{Proposition}
\begin{proof}
Minimality and $\ip{x}{x}=c$ imply \eqref{sf:eq:harmonic} by taking its scalar
product with $x$. Differentiation of $Y$ gives the other three identities.
In particular, substituting $e^{-\omega}x_z=Y_z+\omega_zY$
and its conjugate into the mixed derivative gives the coefficient
$-(\omega_{z\bar z}+|\omega_z|^2)$ of $Y$.
The conformal immersion identity $Y_{zz}=-sY/2+\kappa$ gives \eqref{eq:SHmini}.
Direct scalar products verify \eqref{sf:eq:N}; in particular $\ip{N}{N}=0$.
Since $\ip{Y_z}{Y_{\bar z}}=1/2$, the last coefficient in \eqref{eq:Yhat}
must be $|\mu|^2/2$ for its square to vanish. Substitution of $\mu=2\omega_z$
gives \eqref{sf:eq:dual}; the Codazzi equation for a minimal immersion gives
$D_{\bar z}\kappa=-\omega_{\bar z}\kappa$.
\end{proof}

\noindent\textbf{Riccati integration.} With $s$ as in \eqref{eq:SHmini}, $\varpi=e^{-\omega}$
solves $\varpi_{zz}+s\varpi/2=0$. If $\Phi_z=e^{2\omega}$, then $\Phi e^{-\omega}$ is a second
solution. Thus, locally away from zeros,
\[
 \varpi=(\mathfrak a(\bar z)+\mathfrak b(\bar z)\Phi)e^{-\omega},\qquad \mu=-2\varpi_z/\varpi.
\]
Here $\mathfrak a,\mathfrak b$ are antiholomorphic, or antimeromorphic if poles are allowed. This
gives the local general Riccati solution in this normalization.

\begin{Remark}
For a general Riccati solution,
\[
 L=2D_{\bar z}\kappa+\bar\mu\kappa
    =(\bar\mu-2\omega_{\bar z})\kappa.
\]
Consequently the criterion $\ip{L}{L}=0$ for an adjoint transform holds for every
Riccati choice if $\ip{\kappa}{\kappa}=0$. The special choice $\mu=2\omega_z$
always gives $L=0$, whether or not $\ip{\kappa}{\kappa}=0$.
Also, $\widehat Y$ in \eqref{sf:eq:dual} is normalized by $\ip{Y}{\widehat Y}=-1$;
it need not be the canonical lift of its own projective surface in the same coordinate.
\end{Remark}

\begin{Corollary}\label{pp:MinHn}\label{prop-Ricatti-H}
Every conformal minimal immersion in either space form is S-Willmore.
For $\mu=2\omega_z$, the companion lift in \eqref{sf:eq:dual} is null and
normalized by $\langle Y,\widehat Y\rangle=-1$. A general Riccati solution determines a conformal harmonic $\LL$-lift;
isotropy requires the additional nullity condition on $L$.
\end{Corollary}
\begin{proof}
The Codazzi identity in Proposition~\ref{sf:prop:formulas} gives
$2D_{\bar z}\kappa+\bar\mu\kappa=0$ for the specified solution.
The statements about the two-plane lift then follow from
Theorem~\ref{thm:RuhVilms} and the criteria for S-Willmore surfaces and
isotropic $\LL$-lifts at the end of Section~\ref{sbsc:frame}.
\end{proof}
\section{Local Bj\"orling problems and ideal-boundary data}\label{sc:Bjorling}
The preceding section describes minimal surfaces in the conformal
light-cone model. We now turn to their construction from real analytic
curve data. We first treat curves inside the space forms, then consider
curves on the ideal boundary of hyperbolic space. For the latter problem,
we identify conditions ensuring that the Willmore immersion reconstructed
from the data is hyperbolic minimal on both sides of the boundary.

\subsection{Interior curves in the space forms}

\begin{Theorem}\label{thm:interior}\label{thm:BjoHnoumbilic}
Let $c\in\{-1,0,1\}$ and let $X:I\to\mathcal M(c)$ be a regular real analytic curve. Let $W$ be a real analytic
field with $W(u)\in T_{X(u)}\mathcal M(c)$ satisfying
\[
 \ip{W}{X_u}=0,\qquad |W|^2=|X_u|^2>0.
\]
There is a unique germ of real analytic conformal minimal immersion
$x(u,v)$ with $x(u,0)=X(u)$ and $x_v(u,0)=W(u)$.
Umbilics are allowed, including totally geodesic solutions.
\end{Theorem}
\begin{proof}
In local analytic target coordinates, the harmonic-map equation is an analytic
second-order equation solvable for $x_{vv}$. Analytic Cauchy existence and uniqueness
therefore give a harmonic map with the prescribed data. The quadratic differential
$\ip{x_z}{x_z}dz^2$ is holomorphic and vanishes on $I$, by the two metric conditions.
It vanishes identically. The map is thus conformal, and it is an immersion after
shrinking the neighborhood because $|X_u|>0$. A conformal harmonic immersion
is minimal. The same Cauchy uniqueness proves uniqueness of the germ.
\end{proof}

\noindent\textbf{A constructive DPW version for $c=\pm1$.}
Use the isometry $\mathcal M(c)\to M(c)$, $p\mapsto p-e_c$ (compare \eqref{eq-hn-lightcone-2}), where
\[
 M(c)=\{x\in e_c^\perp:\langle x,x\rangle=c\},
\]
with the future sheet chosen when $c=-1$. We use $X$ and $W$ below
for the transferred curve and tangent field. The preceding existence
statement also includes $c=0$, but the following orthogonal-frame
construction is only for $c=\pm1$. Set $a=|X_u|$,
$E_1=X_u/a$, $E_2=W/a$, and complete these to an analytic adapted orthonormal
frame $\mathcal F=(X,E_1,E_2,N_1,\ldots,N_{n-2})$ in $e_c^\perp$.
Its metric matrix is $\diag(c,I_n)$. Along $I$ write
\[
 \mathcal F^{-1}\mathcal F_u=
 \begin{pmatrix}0&-c\,a\epsilon_1^T\\a\epsilon_1&\Omega\end{pmatrix},
 \quad \Omega\in\mathfrak{so}(n),\quad
 \boldsymbol b=\tfrac a2(\epsilon_1-\sqrt{-1}\epsilon_2),\quad
 \boldsymbol b^*=\tfrac a2(\epsilon_1+\sqrt{-1}\epsilon_2).
\]
Here $\epsilon_j$ are the standard vectors of $\R^n$. Holomorphically extend
$a,\Omega,\boldsymbol b,\boldsymbol b^*$ from $I$ and use
\begin{equation}\label{eq:interiorpotential}
 \eta(\lambda)=
 \begin{pmatrix}0&0\\0&\Omega\end{pmatrix}dz
 +\lambda^{-1}\begin{pmatrix}0&-c\boldsymbol b^T\\\boldsymbol b&0\end{pmatrix}dz
 +\lambda\begin{pmatrix}0&-c(\boldsymbol b^*)^T\\\boldsymbol b^*&0\end{pmatrix}dz.
\end{equation}
The standard local DPW construction for the symmetric space $M(c)$ gives the
same germ. Indeed $\boldsymbol b^T\boldsymbol b=0$ ensures conformality, and at $\lambda=1$ the potential
has the prescribed real-axis frame equation. The two spectral terms give the
transverse field $aE_2=W$. This harmonic-map frame is compatible with the prescribed first-order data.

\subsection{Reflection and propagation of minimality}

We use the \emph{unoriented} Grassmannian of Lorentzian four-planes. It is a local
quotient of the oriented conformal-Gauss-map target and has the same harmonic-map
equation locally. This choice removes an irrelevant orientation sign under reflections.

\begin{Lemma}[Uniqueness for the analytic Cauchy problem for harmonic maps]\label{lem:uniqueness}
Two real analytic harmonic maps to the same analytic pseudo-Riemannian manifold
that have the same value and the same $v$-derivative on $I=\{v=0\}$ agree as germs.
\end{Lemma}
\begin{proof}
Let $f$ and $\widetilde f$ denote the two harmonic maps. In local coordinates
on the target, $f=(f^1,\ldots,f^m)$ satisfies
\[
 f^A_{vv}=-f^A_{uu}
  -\Gamma^A_{BC}(f)(f^B_uf^C_u+f^B_vf^C_v),
\]
where $\Gamma^A_{BC}$ are the Christoffel symbols of the target metric;
$\widetilde f$ satisfies the same equation. Their common values and
$v$-derivatives along $I$ determine every higher $v$-derivative recursively.
Real analyticity gives equality near $I$. The argument is unaffected by the
signature of the nondegenerate target metric.
\end{proof}

\begin{Lemma}[Preservation of a constant spacelike direction]\label{lem:fixed}
Let $y=[Y]$ be a real analytic Willmore immersion near $I$, with conformal Gauss map
$V$ and Hopf differential $\kappa$. Let $e$ be a constant unit spacelike vector.
Suppose along $I$ that
\[
 \ip{Y}{e}=0,\qquad e\in\Span\{Y,Y_u,Y_v\},\qquad \kappa=0.
\]
Then $e\in V(u,v)$ throughout a sufficiently small neighborhood of $I$.
\end{Lemma}
\begin{proof}
Regard $dV$ as taking values in $\operatorname{Hom}(V,V^\perp)$, with
\[
 (dV(\xi))(S)=\pr_{V^\perp}(\partial_\xi S)
\]
for a local section $S$ of $V$. The structure equations \eqref{eq:structure} include
\[
 Y_{zz}=-\tfrac s2Y+\kappa,\qquad
 Y_{z\bar z}=-\ip{\kappa}{\bar\kappa}Y+\tfrac12N.
\]
They imply $dV(\partial_v)$ annihilates $Y,Y_u,Y_v$ wherever $\kappa=0$.
In particular $(dV(\partial_v))(e)=0$ along $I$.

Let $r_e(w)=w-2\ip{w}{e}e$ be Lorentz reflection. It induces an isometry
$\widetilde r_e$ of the unoriented Grassmannian. Along $I$, $\widetilde r_e(V)=V$ because $e\in V$.
On a tangent vector $A:V\to V^\perp$, its differential is
$d\widetilde r_e(A)=A\circ r_e|_V$, since $r_e$ is the identity on $V^\perp$.
Thus $d\widetilde r_e(A)=A$ when $A(e)=0$.

The maps $V$ and $\widetilde r_e\circ V$ are harmonic because $y$ is Willmore, and they have
the same Cauchy data. Lemma~\ref{lem:uniqueness} gives $\widetilde r_e\circ V=V$.
Near an initial plane containing $e$, an $r_e$-invariant four-plane still contains
$e$: its negative eigenspace has locally constant dimension one.
Consequently $e\in V$ near $I$.

\end{proof}

\begin{Lemma}[Minimality criterion]\label{lem:minimality}
Let $e$ be a unit spacelike vector and let $y=[Y]$ be a conformal immersion with
$\nu=\ip{Y}{e}\ne0$. Put $\varepsilon=\operatorname{sign}\nu$ and
\begin{equation}\label{eq:projection}
 x=Y/|\nu|-\varepsilon e\in e^\perp.
\end{equation}
Then $\ip{x}{x}=-1$ and $x$ is future pointing. This hyperbolic immersion is
minimal if and only if $e\in V$.
\end{Lemma}
\begin{proof}
The norm and orthogonality assertions follow by taking scalar products;
$\langle x,Y\rangle=-|\nu|<0$ fixes the future time orientation. Write $H$ for the
hyperbolic mean-curvature vector. A lift is $\tilde x=x+\varepsilon e$ and
$x_{z\bar z}=e^{2\omega}(x+H)/2$. Hence
\[
 V=\Span\{x+\varepsilon e,x_u,x_v,x+H\}.
\]
The vectors $x,x_u,x_v,H$ have mutually orthogonal summands in their indicated
normal and tangent directions. Comparing components shows that $e\in V$
is equivalent to $H=0$.
\end{proof}

\subsection{The local problem at infinity}

\begin{Theorem}\label{thm:main}\label{thm-Bjorling-infi-m}\label{thm-Bjorling-m-umbilic}
Let $y=[Y]$ be a real analytic conformal Willmore immersion near $I=\{v=0\}$.
Let $e$ be a constant unit spacelike vector. Assume that the boundary curve lies in
$\SSS^{n-1}_\infty=\{[Y]:\ip{Y}{e}=0\}$, that the surface meets this sphere
orthogonally along $I$, and that $\kappa|_I=0$.
After shrinking the neighborhood, each of its two sides gives by
\eqref{eq:projection} a conformal minimal immersion into $\HH^n$, with the given
curve as its local ideal boundary.
\end{Theorem}
\begin{proof}
Orthogonality to the sphere at infinity means that $e$ is tangent to the projective
surface along the boundary, equivalently
$e\in\Span\{Y,Y_u,Y_v\}$. Lemma~\ref{lem:fixed} gives $e\in V$ near $I$.
Put $\nu=\langle Y,e\rangle$. Since $\nu=0$ on $I$, also $\nu_u=\ip{Y_u}{e}=0$ there.
As $e$ is a unit vector in $\Span\{Y,Y_u,Y_v\}$ and $\ip{Y_u}{Y_u}=\ip{Y_v}{Y_v}>0$,
$\ip{Y_u}{Y_v}=0$, the $Y_v$-component of $e$ is nonzero; hence $\nu_v\ne0$ on $I$. Thus
$\nu^{-1}(0)=I$ locally and its sign distinguishes the two sides.
Lemma~\ref{lem:minimality} gives minimality on both sides. Projectively the lift
extends to $[Y]|_I$, which is precisely the local ideal boundary.
There is no hyperbolic immersion defined on $I$ itself.
\end{proof}

\subsection{Admissible data and the boundary potential}

The following construction supplies the required initial sphere congruence for every regular analytic boundary arc.

\begin{Theorem}\label{thm:data}
Let $\beta:I\to\SSS^{n-1}$ be a regular real analytic arc, reparametrized by
round arclength. Use coordinates $\R^{n+1,1}=\R\times\R\times\R^n$, with
$e=(0,1,0)=e_1$ and $\mathcal P^-=e$. Define
\begin{align}
 \mathcal Y&=(1,0,\beta),& \mathcal P^+&=(0,0,\beta'),& \mathfrak q&=|\beta''|^2,\\
 \widehat{\mathcal Y}&=\mathcal Y''+\tfrac{\mathfrak q}{2}\mathcal Y,&
 \mathcal V&=\Span\{\mathcal Y,\widehat{\mathcal Y},\mathcal P^+,\mathcal P^-\},&
 \mathcal Z&=[\mathcal Y\wedge\widehat{\mathcal Y}].\label{eq:boundarydata}
\end{align}
Fix the transverse orientation by
$P^-|_I=\mathcal P^-$.
For every real analytic section $\zeta=\widehat{\mathcal P}^{-}$ of $\mathcal V^\perp$, the generalized Willmore
Bj\"orling theorem produces a unique germ with these data and
\[
 (\widehat Y_v)^\perp|_I=\zeta.
\]
This germ satisfies Theorem~\ref{thm:main}; in particular it supplies minimal
surface germs on the two sides of the sphere at infinity.
\end{Theorem}
\begin{proof}
Because $|\beta|=|\beta'|=1$,
\[
 \ip{\mathcal Y'}{\mathcal Y'}=1,\quad \ip{\mathcal Y''}{\mathcal Y}=-1,\quad
 \ip{\mathcal Y''}{\mathcal Y'}=0,\quad \ip{\mathcal Y''}{\mathcal Y''}=\mathfrak q.
\]
It follows that
\[
 \ip{\widehat{\mathcal Y}}{\widehat{\mathcal Y}}=0,\qquad
 \ip{\mathcal Y}{\widehat{\mathcal Y}}=-1,\qquad
 \mathcal P^+,\mathcal P^-\perp \mathcal Y,\widehat{\mathcal Y},\qquad \mathcal P^+\perp\mathcal P^-.
\]
Both $\mathcal Y$ and $\widehat{\mathcal Y}$ are future pointing, since $\mathcal Y$ is and
$\ip{\mathcal Y}{\widehat{\mathcal Y}}=-1$.
Thus $\mathcal V$ has Lorentzian signature $(3,1)$, and $\mathcal Y$ envelopes $\mathcal V$.
These are precisely the initial-data hypotheses of the generalized theorem
\cite[Theorem 8.7]{BW}, with $\zeta$ as the additional transverse normal datum.

For the resulting adapted frame choose $P^+|_I=\mathcal P^+$, $P^-|_I=e$.
Their $u$-derivatives are
\[
 (\mathcal P^+)'=\widehat{\mathcal Y}-\tfrac{\mathfrak q}{2}\mathcal Y\in \mathcal V,\qquad e'=0.
\]
The real and imaginary parts of the Hopf field are the normal components of
these two frame derivatives, so $\kappa|_I=0$ by Corollary~\ref{coro:umbilic}.
The frame equations also give $\mu_1=\mu_2=0$ along $I$:
$\mathcal Y'=\mathcal P^+$ gives the first, and $(\mathcal P^-)'=0$ gives the second.
Consequently $Y_v|_I=\mathcal P^-=e$ in the canonical gauge. For $\nu=\langle Y,e\rangle$, this gives $\nu_v|_I=1$,
so the intersection with the sphere at infinity is orthogonal.
Theorem~\ref{thm:main} applies. Uniqueness is the uniqueness of the Willmore
Bj\"orling germ with all the data, including $\zeta$, fixed.
\end{proof}

\begin{Remark}\label{rm:unit-speed}
The proof of Theorem~\ref{thm:data} uses only $\ip{\mathcal Y}{\mathcal Y}=0$,
$\ip{\mathcal Y'}{\mathcal Y'}=1$ and $\mathcal Y\perp e$. Hence it applies to
any regular parameter $u$ of $\beta$ if we use the unit-speed lift
$\mathcal Y=(1,0,\beta)/|\beta'|$, together with $\mathcal P^+=\mathcal Y'$,
$\mathfrak q=\ip{\mathcal Y''}{\mathcal Y''}$ and
$\widehat{\mathcal Y}=\mathcal Y''+\frac{\mathfrak q}2\mathcal Y$.
\end{Remark}

\subsubsection*{The explicit boundary potential}

For an arbitrary regular analytic parameter, use instead
$\mathcal Y=(1,0,\beta)/|\beta'|$, $\mathcal P^+=\mathcal Y'$,
$\mathfrak q=\langle \mathcal Y'',\mathcal Y''\rangle$ and
$\widehat{\mathcal Y}=\mathcal Y''+(\mathfrak q/2)\mathcal Y$.
Then $\langle \mathcal Y',\mathcal Y'\rangle=1$, and the scalar-product identities
in the preceding proof still hold. The null vector $\widehat{\mathcal Y}$
is future pointing because $\langle \mathcal Y,\widehat{\mathcal Y}\rangle=-1$.
Thus the same construction and formulas apply; this is the normalization
used in the numerical examples.

Choose analytic orthonormal $\varPsi_1,\ldots,\varPsi_{n-2}$ in $\mathcal V^\perp$. Put
\[
 \rho=-\mathfrak q/2,\quad g_j=\ip{\widehat{\mathcal Y}'}{\varPsi_j},\quad
 h_j=\ip{\zeta}{\varPsi_j},\quad
 \gamma_j=g_j-\sqrt{-1}h_j,\quad d_{ji1}=\ip{\varPsi_i'}{\varPsi_j}.
\]
Write $\gamma=(\gamma_1,\ldots,\gamma_{n-2})^T$. Put $d_1=(d_{ji1})$.
Here $j$ is the row index and $i$ the column index.
All of $\rho,g_j,h_j,d_{ji1}$ are real analytic, and $d_1^T=-d_1$.
This is a specialization of the boundary-potential formula
\eqref{eq:boundarypot3}. In the notation of \eqref{eq:FS}, the present data give
$\mu_1=\mu_2=\rho_2=0$, $k_{\mathrm R}=k_{\mathrm I}=0$, and $\rho_1=\rho$;
moreover, $\gamma_{j1}=g_j$ and $\gamma_{j2}=-h_j$.
Indeed, $\rho_2=\langle\widehat{\mathcal Y}',e\rangle=0$
because $e$ is constant and $\widehat{\mathcal Y}\perp e$.
Substituting these coefficients into \eqref{eq:boundarypot3}, with
$\mathcal A=0$, gives the following boundary potential.
Extend the coefficient functions holomorphically and set
\begin{equation}\label{eq:Bboundary}
 \mathcal B=\frac1{2\sqrt2}
 \begin{pmatrix}
 \rho+1&\rho-1\\
 -\sqrt{-1}(\rho+1)&-\sqrt{-1}(\rho-1)\\
 \gamma&\gamma
 \end{pmatrix},\qquad \mathcal B^\sharp=\diag(1,-1)\mathcal B^T,
 \quad \mathcal C=\diag(0_2,d_1).
\end{equation}

Then the Willmore boundary potential is
\begin{equation}\label{eq:boundarypotential}
 \eta=\left[
 \lambda^{-1}\begin{pmatrix}0_2&\mathcal B^\sharp\\\mathcal B&0_n\end{pmatrix}
 +\begin{pmatrix}0_2&0\\0&\mathcal C\end{pmatrix}
 +\lambda\begin{pmatrix}0_2&(\mathcal B^*)^\sharp\\\mathcal B^*&0_n\end{pmatrix}
 \right]dz,
 \qquad \mathcal B^*(z)=\overline{\mathcal B(\bar z)}.
\end{equation}
Here $\mathcal F$ is the boundary frame defined before Theorem~\ref{thm:boundary-potential},
with normal orientation chosen to make $\mathcal F\in\SOn$, and the reconstruction
from $\eta$ proceeds as in Remark~\ref{rm:potential}~(1), (2).
By Theorem~\ref{thm:boundary-potential}, $\eta$ is a boundary potential for these data,
including the umbilic curve, and along $I$
\[
 \pr_{V^\perp}(\widehat Y_u)\big|_I=\sum_j g_j\varPsi_j,\qquad
 \pr_{V^\perp}(\widehat Y_v)\big|_I=\sum_j h_j\varPsi_j=\zeta.
\]

\subsection{Equivariance of the boundary construction}

The following consequence of Cauchy uniqueness records the transformation
of the transverse datum, including reversal of the transverse coordinate.
The plane congruences are regarded as unoriented, as above.
\begin{Proposition}[Symmetry of normalized data]\label{prop:equivariance}
Let $(\mathcal Y,\widehat{\mathcal Y},\mathcal V,\zeta)$ be normalized analytic
ideal-boundary Bj\"orling data, with $\mathcal P^-|_I=e$, as above.
Let $R$ be a Lorentz isometry preserving the time orientation with $Re=\chi e$,
where $\chi=\pm1$, and let $\varphi(u)=\pm u+t_0$. Suppose, wherever $u,\varphi(u)\in I$, that
\begin{equation}\label{eq:symmetry-data}
 \begin{split}
 \mathcal Y(\varphi(u))&=R\mathcal Y(u),\qquad
 \widehat{\mathcal Y}(\varphi(u))=R\widehat{\mathcal Y}(u),\\
 \mathcal V(\varphi(u))&=R\mathcal V(u),\qquad
 \zeta(\varphi(u))=\chi R\zeta(u).
 \end{split}
\end{equation}

Then the reconstructed normalized germ satisfies
\begin{equation}\label{eq:symmetry-germ}
 Y(\varphi(u),\chi v)=RY(u,v),\qquad
 Z(\varphi(u),\chi v)=RZ(u,v).
\end{equation}

In particular, taking $R=r_e$, $\varphi(u)=u$ and $\chi=-1$,
the condition $\zeta=0$ gives reflection symmetry across the sphere at
infinity. Conversely, this equivariance of the normalized lifted germ
forces $\zeta=0$.
\end{Proposition}

\begin{proof}
The change $(u,v)\mapsto(\varphi(u),\chi v)$ is an isometry
of the flat parameter metric; it is conformal or anticonformal.
Thus $\widetilde Y(u,v)=R^{-1}Y(\varphi(u),\chi v)$ is again
a canonical Willmore lift, with the corresponding transformed
conformal harmonic two-plane lift. Its boundary position, companion
and conformal Gauss map agree with the original data by
\eqref{eq:symmetry-data}. Its transverse normal datum is
\[
 \chi R^{-1}\zeta(\varphi(u))=\zeta(u).
\]
Also $\widetilde Y_v|_I=\chi R^{-1}e=e$. The uniqueness of
the full normalized Bj\"orling germ gives \eqref{eq:symmetry-germ}.
The argument is local along the common boundary interval.
For $R=r_e$, all the initial planes contain $e$, while
$\zeta\in \mathcal V^\perp\subset e^\perp$; hence $r_e\zeta=\zeta$.
The last equation of \eqref{eq:symmetry-data} is therefore
$\zeta=-\zeta$. Differentiating the companion of an equivariant
lift gives the same necessary condition.
\end{proof}

For $\chi=1$, one-parameter groups $R_{t_0}$ and translations
$\varphi(u)=u+t_0$ propagate rotational or screw symmetry whenever
the full normalized data are equivariant. This applies in particular
to the helicoid data below. For round-sphere isometries
$R=\operatorname{diag}(1,\chi,A)$, $A\in O(n)$, the position
condition reduces to $\beta(\varphi(u))=A\beta(u)$.
The transverse datum must still satisfy the last condition in
\eqref{eq:symmetry-data}; symmetry of the boundary curve alone
does not suffice.

\subsection{The cubic boundary coefficient in dimension three}
\label{sec:cubic-boundary}

We relate the transverse datum to the coefficient $u_3$ of
Alexakis--Mazzeo \cite[Sections 2 and 6]{AM2010}. The normalization matters:
in this subsection we use the upper half-space metric
$r^{-2}(dq_1^2+dq_2^2+dr^2)$, Euclidean arclength $u$ on the boundary,
and a transverse conformal coordinate $v$ increasing into $r>0$.
Let $\beta(u)\subset\mathbb R^2$ be the boundary curve, let $n(u)$ be
its chosen Euclidean unit normal, and write $\beta''=\varkappa n$.
The compactified minimal surface is a normal graph
\begin{equation}\label{eq:cubic-graph}
 Q(u,r)=(\beta(u)+U(u,r)n(u),r),\qquad
 U(u,r)=\tfrac12\varkappa(u)r^2+u_3(u)r^3+O(r^4).
\end{equation}
Here the expansion is for the analytic germs considered in this paper.
To fix the corresponding light-cone gauge, put
\[
 \iota_{\mathrm E}(Q)=\bigl((1+|Q|^2)/2,(1-|Q|^2)/2,Q\bigr),\qquad
 e=(0,0,0,0,1),\qquad \mathcal Y=\iota_{\mathrm E}(\beta,0).
\]
Then $\langle d\iota_{\mathrm E},d\iota_{\mathrm E}\rangle=|dQ|^2$ and
$\langle\mathcal Y',\mathcal Y'\rangle=1$. Thus the boundary construction
applies with $\mathfrak q=\langle\mathcal Y'',\mathcal Y''\rangle$ and
$\widehat{\mathcal Y}=\mathcal Y''+\mathfrak q\mathcal Y/2$:
its proof uses only these light-cone identities and $\mathcal Y\perp e$.
Choose the unit conformal normal
\[
 \varPsi=(d\iota_{\mathrm E})_{(\beta,0)}(n,0)+\varkappa\mathcal Y.
\]

\begin{Proposition}\label{prop:zeta-cubic}
In this gauge the transverse datum is
\begin{equation}\label{eq:zeta-cubic}
 \zeta=3u_3\varPsi,\qquad h=\langle\zeta,\varPsi\rangle=3u_3.
\end{equation}
Consequently an analytic minimal germ admits reflection across $r=0$
if and only if $u_3=0$. For a smooth family of complete properly embedded
minimal surfaces to which the first-variation formula of
\cite[Theorem 6.1]{AM2010} applies, and boundary normal variation
$\dot\beta=\phi n$, that formula becomes
\begin{equation}\label{eq:area-zeta}
 \delta\mathcal A=-\int_{\partial\Sigma}h\phi\,du.
\end{equation}
\end{Proposition}
\begin{proof}
Let $F(u,v)$ be the compactified minimal surface \eqref{eq:cubic-graph},
written in conformal coordinates with boundary parameter $u$, and write
$F^*g_{\mathrm E}=e^{2\omega}(du^2+dv^2)$ and $Y=e^{-\omega}\iota_{\mathrm E}(F)$.
Write $e_r=(0,0,1)$. Along $v=0$, $F_u=(\beta',0)$, $F_v=e_r$, and $\omega=\omega_v=0$;
hence $Y_v=e$. The frame equations give $\mu|_I=0$ and
$\kappa|_I=0$. Differentiating
$N=\tfrac12(Y_{uu}+Y_{vv})+2\langle\kappa,\bar\kappa\rangle Y$
and \eqref{eq:Yhat}, and using $Y_{uuv}=0$, yields
\[
 h=\tfrac12\langle Y_{vvv},\varPsi\rangle\quad\hbox{on }I.
\]
To compare the graph and conformal coordinates, write
$F(u,v)=Q(\upsilon(u,v),r(u,v))$. On $I$,
$\upsilon=u$, $r=0$, $\upsilon_v=0$ and $r_v=1$.
Since $F_{uv}=0$, differentiating the conformality identities gives
$\upsilon_{vv}=r_{vv}=0$. Therefore \eqref{eq:cubic-graph} implies
\[
 \langle F_{vvv},(n,0)\rangle=6u_3.
\]
The same identities give $F_{vv}=(\varkappa n,0)$ on $I$.
In differentiating $Y=e^{-\omega}\iota_{\mathrm E}(F)$ three times, the scale terms
are multiples of $\mathcal Y$ or $e$, and the quadratic terms in $\iota_{\mathrm E}$
vanish because $F_v\perp F_{vv}$. Thus
$\langle Y_{vvv},\varPsi\rangle=\langle F_{vvv},(n,0)\rangle$,
proving \eqref{eq:zeta-cubic}.

Proposition~\ref{prop:equivariance} gives the reflection equivalence;
the reflected graph is equivalently even in $r$.
Finally, the formula
$\delta\mathcal A=-3\int_{\partial\Sigma}u_3\phi\,du$ of
\cite{AM2010} gives \eqref{eq:area-zeta}.
\end{proof}
The same normal $n$ is used in \eqref{eq:cubic-graph} and in $\dot\beta=\phi n$,
as in \cite[Sections 2.3 and 6.2]{AM2010}; the product $u_3\phi$, and hence
\eqref{eq:area-zeta}, does not depend on the choice of $n$.
This identifies the DPW transverse datum with the classical cubic
boundary coefficient $u_3$ in a common gauge. It does not prescribe $u_3$ independently
for a complete filling: global regularity can constrain this coefficient.
The scalar $h$ here is computed after the stated change of chart and
arclength normalization; it is not an unweighted scalar invariant under
arbitrary reparametrizations or changes of conformal compactification.

\section{Examples}\label{sc:Ex}
\subsection{Totally geodesic models}

The conformal immersion
\[
 x(u,v)=(\operatorname{sech}v\cos u,\operatorname{sech}v\sin u,
          \tanh v,0)\subset \mathbb S^3
\]
has metric $\operatorname{sech}^2v(du^2+dv^2)$ and lies in a great
$\mathbb S^2$. Its Bj\"orling data at $v=0$ satisfy Theorem~\ref{thm:interior},
although every point is umbilic.
In the hyperboloid model, the analogous immersion
\[
 x(u,v)=(\sec v\cosh u,\sec v\sinh u,\tan v,0),
 \qquad |v|<\pi/2,
\]
has metric $\sec^2v(du^2+dv^2)$ and is a totally geodesic
$\mathbb H^2\subset\mathbb H^3$.
Both examples embed in the corresponding higher-dimensional space forms.

\subsection{The hyperbolic helicoid}\label{ex:helicoid}

A classical hyperbolic helicoid \cite{Mori1982} gives explicit data for
both the interior problem and the ideal-boundary construction.
In the hyperboloid model, write
\begin{equation}\label{ex:helicoid-exact}
 x_a(s,t)=(\cosh s\cosh t,\cosh s\sinh t,
                 \sinh s\cos(at),\sinh s\sin(at)).
\end{equation}
Its metric is $ds^2+E_a(s)dt^2$, where
$E_a(s)=\cosh^2s+a^2\sinh^2s$. Both diagonal coefficients of the
second fundamental form vanish, so it is minimal.
Along its axis the interior Bj\"orling data are
\[
 X(t)=(\cosh t,\sinh t,0,0),\qquad
 W(t)=(0,0,\cos(at),\sin(at)).
\]
They satisfy $\langle X_t,W\rangle=0$ and $|X_t|=|W|=1$.
The ideal boundary consists of the arcs
\begin{equation}\label{ex:helicoid-boundary}
 \beta_a^{\pm}(t)=(\tanh t,\ \pm\operatorname{sech}t\cos(at),
                              \ \pm\operatorname{sech}t\sin(at)),
 \qquad t\in\mathbb R,
\end{equation}
together with their two common limiting points.

\begin{figure}[!t]
\centering
\includegraphics[width=.60\textwidth]{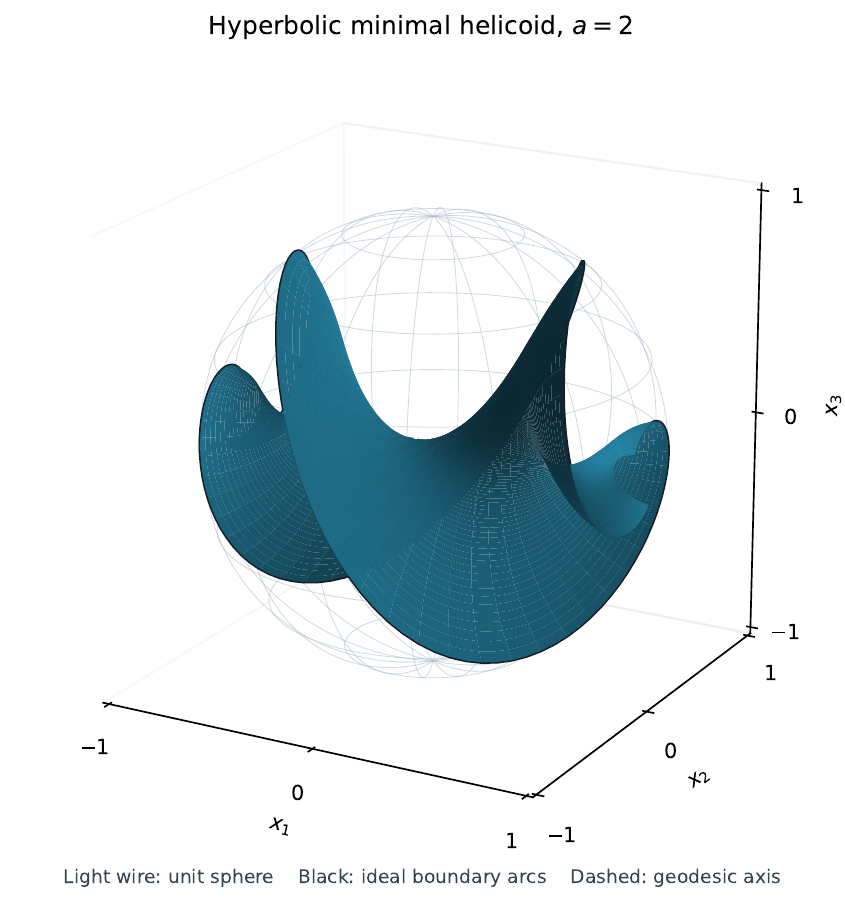}
\caption{Numerical DPW reconstruction of the classical hyperbolic
helicoid with $a=2$ in the Poincar\'e ball. The black ideal-boundary arcs
lie on the unit sphere, shown by the light wire; the dashed line is the
geodesic axis. The cuts at $t=\pm2.6$ are display truncations.
The surface mesh is reconstructed from the constant boundary potential;
the explicit formula is used for comparison.}
\label{fig:helicoid}
\end{figure}

For the Willmore boundary potential, we keep the parameter $t$ and
use its canonical lift, rather than round arclength. Put
$\delta=\sqrt{1+a^2}$, $e=(0,1,0,0,0)$, and
\[
 \begin{split}
 \mathcal Y&=\delta^{-1}(\cosh t,0,\sinh t,\cos(at),\sin(at)),\\
 \widehat{\mathcal Y}&=\tfrac\delta2(\cosh t,0,\sinh t,-\cos(at),-\sin(at)),\\
 \varPsi&=\delta^{-1}(-a\sinh t,0,-a\cosh t,-\sin(at),\cos(at)).
 \end{split}
\]
Then $\langle \mathcal Y',\mathcal Y'\rangle=1$,
$\widehat{\mathcal Y}=\mathcal Y''+(a^2-1)\mathcal Y/2$, and $\varPsi$ is a unit normal
to $\operatorname{span}\{\mathcal Y,\widehat{\mathcal Y},\mathcal Y',e\}$.
Direct differentiation gives
\begin{equation}\label{ex:helicoid-data}
 \rho=\frac{1-a^2}{2},\qquad g_1=\langle\widehat{\mathcal Y}',\varPsi\rangle=-a,
 \qquad h_1=0,\qquad \mathcal C=0.
\end{equation}

These are constant coefficients in \eqref{eq:Bboundary}--\eqref{eq:boundarypotential},
with $\gamma_1=-a$ and the initial frame given there at $t=0$.
To check the transverse datum, set
$v=\int_s^\infty E_a(\sigma)^{-1/2}d\sigma$.
The canonical compactified lift is
$Y=(x_{a,0},1,x_{a,1},x_{a,2},x_{a,3})/\sqrt{E_a(s)}$.
As analytic functions of $v$ near $v=0$, its $e$ component is odd and its other
components are even;
hence $Y_v=e$ and $(\widehat Y_v)^\perp=0$.
This identifies the data of the classical helicoid with the Willmore
Bj\"orling construction, including their transverse normalization.

The screw symmetry follows directly from Proposition~\ref{prop:equivariance}.
Let $R_{t_0}$ fix $e$, act on the first and third coordinates by the Lorentz
boost of rapidity $t_0$, and rotate the last two coordinates through angle $at_0$.
The displayed data satisfy
$\mathcal Y(t+t_0)=R_{t_0}\mathcal Y(t)$,
$\widehat{\mathcal Y}(t+t_0)=R_{t_0}\widehat{\mathcal Y}(t)$ and
$\varPsi(t+t_0)=R_{t_0}\varPsi(t)$. The same symmetry persists when the
transverse normal datum is varied as follows.

\begin{Corollary}\label{coro:helicoid-family}
Fix $a\in\mathbb R$ and the normalized boundary data
$\mathcal Y,\widehat{\mathcal Y},\mathcal V$ displayed above.
For each $b\in\mathbb R$, prescribe $\zeta_b=b\varPsi$.
These data determine a unique normalized Willmore germ $Y_b$, whose two
sides are helicoidal minimal surface germs in hyperbolic space, including
when $b\ne0$, and whose ideal boundary is the same arc
$\beta_a^+$. Its boundary-potential coefficients are
\[
 \rho=\frac{1-a^2}{2},\qquad \gamma_1=-a-\sqrt{-1}\,b,\qquad \mathcal C=0.
\]
The germs satisfy, wherever both sides are defined,
\[
 Y_b(t+t_0,v)=R_{t_0}Y_b(t,v),\qquad
 Y_{-b}(t,v)=r_eY_b(t,-v).
\]
At $b=0$ this is the classical helicoid germ. Within this family,
reflection equivariance $Y_b(t,-v)=r_eY_b(t,v)$ holds exactly when $b=0$.
Distinct values of $b$ give distinct normalized germs with the fixed
boundary data.
\end{Corollary}
\begin{proof}
Theorem~\ref{thm:data} and Remark~\ref{rm:unit-speed} give existence,
uniqueness and minimality on both sides. Here $g_1=-a$ and $h_1=b$, giving
the stated coefficients. Since $R_{t_0}e=e$ and
$\zeta_b(t+t_0)=R_{t_0}\zeta_b(t)$, Proposition~\ref{prop:equivariance}
gives screw equivariance. Reflection fixes the boundary lifts and their
boundary values of the conformal Gauss map, while its action together with $v\mapsto-v$ changes the
transverse datum to $-b\varPsi$. Uniqueness therefore gives the second
identity. The reflection criterion in that proposition implies $b=0$.
The identification with the classical helicoid at $b=0$ was established
above. Finally, the transverse normal datum of a normalized germ recovers
$b$, so different values cannot give the same normalized germ.
\end{proof}

In particular, the ideal-boundary arc alone does not determine the minimal
surface germ, even under the prescribed screw symmetry.

\begin{Corollary}[Local classification for a fixed boundary orbit]
\label{coro:orbit-classification}
Let $n\ge3$, and let $R_t\in SO^+(1,n+1)$ be a one-parameter group
fixing $e$. Fix normalized analytic ideal-boundary data
$(\mathcal Y,\widehat{\mathcal Y},\mathcal V)$ from
Theorem~\ref{thm:data} and Remark~\ref{rm:unit-speed}, satisfying
\[
 (\mathcal Y,\widehat{\mathcal Y},\mathcal V)(t+t_0)
 =R_{t_0}(\mathcal Y,\widehat{\mathcal Y},\mathcal V)(t).
\]
Work on an interval containing $0$, without identifying its endpoints.
The normalized analytic Willmore germs with these boundary data,
$Y_v|_I=e$, and $Y(t+t_0,v)=R_{t_0}Y(t,v)$ are parametrized bijectively by
$\zeta_0\in\mathcal V(0)^\perp\cong\mathbb R^{n-2}$.
Their two sides are minimal in the corresponding hyperbolic charts.
In the equivariant normal frame $\varPsi_j(t)=R_t\varPsi_j(0)$, the
boundary potential has constant coefficients, with
\[
 \zeta(t)=\sum_{j=1}^{n-2}b_j\varPsi_j(t),\qquad
 \gamma_j=g_j-\sqrt{-1}\,b_j,\qquad b_j\in\mathbb R.
\]
For the boundary orbit of Corollary~\ref{coro:helicoid-family} in
$\mathbb H^3$, this is precisely its parameter $b$.
\end{Corollary}
\begin{proof}
Each $\zeta_0$ defines the analytic normal section $\zeta(t)=R_t\zeta_0$.
The boundary construction and Proposition~\ref{prop:equivariance} give
existence, minimality and equivariance. Conversely, differentiating an
equivariant canonical lift and its companion shows
$\zeta(t+t_0)=R_{t_0}\zeta(t)$, so $\zeta$ is determined by $\zeta(0)$.
Uniqueness for the full normalized data proves the asserted bijection.
Writing $R_t=\exp(tA_0)$, all boundary frame vectors and their derivatives
are obtained by applying $R_t$ to their values at $0$. Their scalar
products, hence $\rho,g_j,d_{ji1}$ and the coefficients $b_j$, are
constant. Formula~\eqref{eq:boundarypotential} gives the final assertion.
\end{proof}
This classifies normalized germs with fixed boundary data, not congruence
classes of complete surfaces. In particular, residual ambient symmetries
may identify different parameter vectors after the normalization is forgotten.
For a periodic orbit, descent would additionally require
$R_T\zeta_0=\zeta_0$ at any imposed period $T$.

\begin{Proposition}[Reduction to a totally geodesic subspace]
\label{prop:dimension-reduction}
Let $E\subset\mathbb R^{n+1,1}$ be a Lorentzian subspace of dimension
$m+2$, where $2\le m<n$, containing $e$. Suppose the normalized
ideal-boundary data of Theorem~\ref{thm:data} satisfy $\mathcal Y(I)\subset E$.
Then the reconstructed germ satisfies $Y\in E$ if and only if
$\zeta(I)\subset E$. In this case its two hyperbolic pieces lie in the
totally geodesic copies of $\mathbb H^m$ determined by $E\cap e^\perp$.
\end{Proposition}
\begin{proof}
The boundary formulas imply $\widehat{\mathcal Y},\mathcal Y'\in E$
and $\mathcal V\subset E$. Let $S$ be the Lorentz isometry equal to
the identity on $E$ and minus the identity on $E^\perp$.
If $\zeta\in E$, the lifts $Y$ and $SY$ have identical normalized
Bj\"orling data, including $Y_v|_I=e$ and the transverse datum.
The geometric Bj\"orling uniqueness theorem applies also to this
possibly orientation-reversing ambient isometry, and gives $SY=Y$.
Thus $Y\in E$. Conversely, if $Y\in E$, its canonical companion and
its derivatives lie in the fixed subspace $E$. Since $V\subset E$ is
nondegenerate, normal projection preserves $E$, so
$\zeta=(\widehat Y_v)^\perp|_I\in E$.
The hyperbolic projection of a lift in $E$, with $e\in E$,
lies in $E\cap e^\perp$, proving the last assertion.
\end{proof}
Thus a boundary contained in a lower-dimensional ideal sphere does not
alone force reduction: the transverse datum must lie in the same
ambient subspace. For an invariant subspace $E$ in
Corollary~\ref{coro:orbit-classification}, this condition reduces to
$\zeta_0\in E\cap\mathcal V(0)^\perp$.

Ripoll \cite[Theorem~3.6]{Ripoll1989} already classifies helicoidal
minimal surfaces in $\mathbb H^3$ by a one-parameter family of generating
curves. His foliation and stability results assume $|a|<1$;
\cite[Theorem~C]{Ripoll1989} gives uniqueness for a prescribed pair of loxodromic ideal
boundary curves in the corresponding angle range, without assuming
regularity at infinity. Our construction instead fixes one boundary orbit
and prescribes its transverse datum. It provides a constant DPW potential
and a local analytic Willmore extension across that orbit. No identification
of our parameter $b$ with Ripoll's generating-curve parameter, or claim
of a new global helicoidal family, is made here.

\begin{figure}[!htbp]
\centering
\includegraphics[width=.95\textwidth]{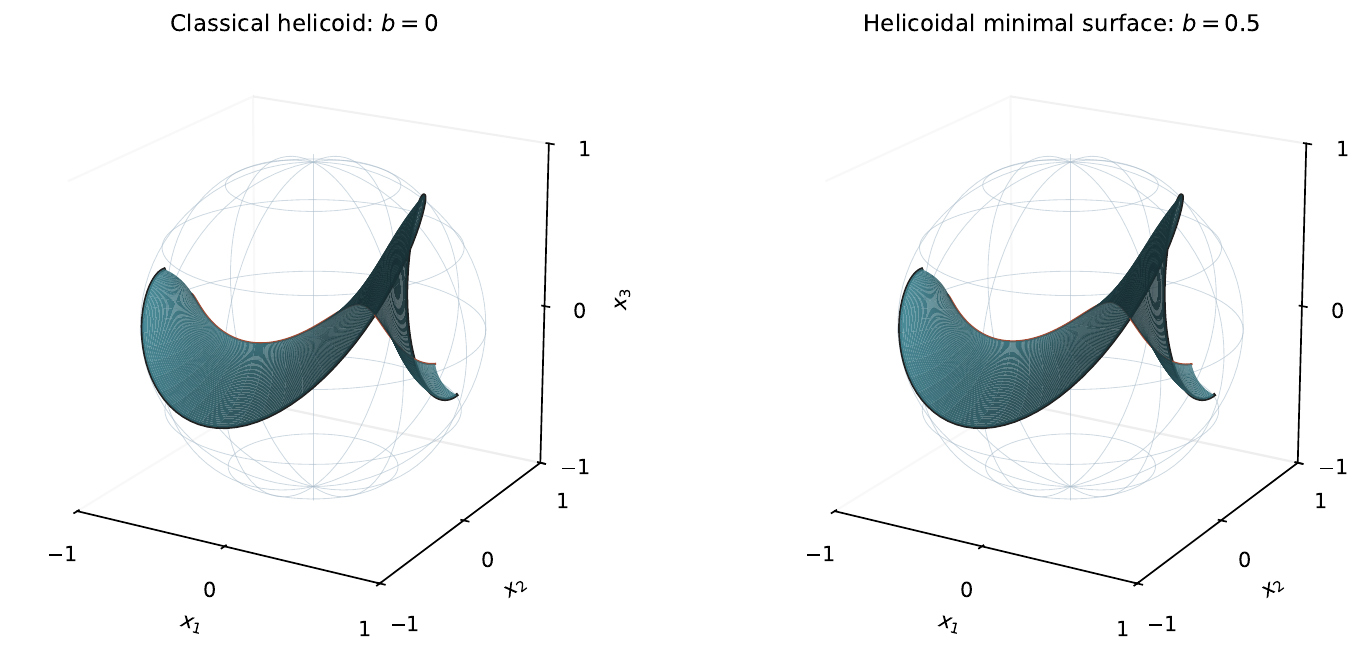}
\caption{Helicoidal minimal collars with the same ideal-boundary arc and
screw motion ($a=2$): $b=0$ on the left and $b=0.5$ on the right.
The black curve is the common ideal-boundary arc on the unit sphere;
the brown edge is the parameter truncation $v=0.65$. Only the local
collar is displayed; no continuation through the axis is assumed.}
\label{fig:helicoidal-family}
\end{figure}

Figure~\ref{fig:helicoidal-family} compares the local collars for $a=2$,
$b=0$ and $b=0.5$, reconstructed from their constant boundary potentials.

This is a local family near the ideal-boundary arc. Thus screw symmetry and the boundary
arc alone do not select the classical helicoid, whereas reflection
symmetry selects it within this family.

For Figure~\ref{fig:helicoid}, the constant potential gives
$F_{\mathrm{hol}}(z,\lambda)=\exp(z\eta/dz)$. Loop factorization reconstructs a
transverse curve, and Proposition~\ref{prop:equivariance} supplies its
screw orbit. Two boundary charts related by a half-turn cover the
displayed helicoid; the explicit formula \eqref{ex:helicoid-exact}
provides an independent check.

\subsection{An analytic boundary without imposed symmetry}\label{ex:mixed-boundary}

\begin{figure}[!ht]
\centering
\includegraphics[width=.36\textwidth]{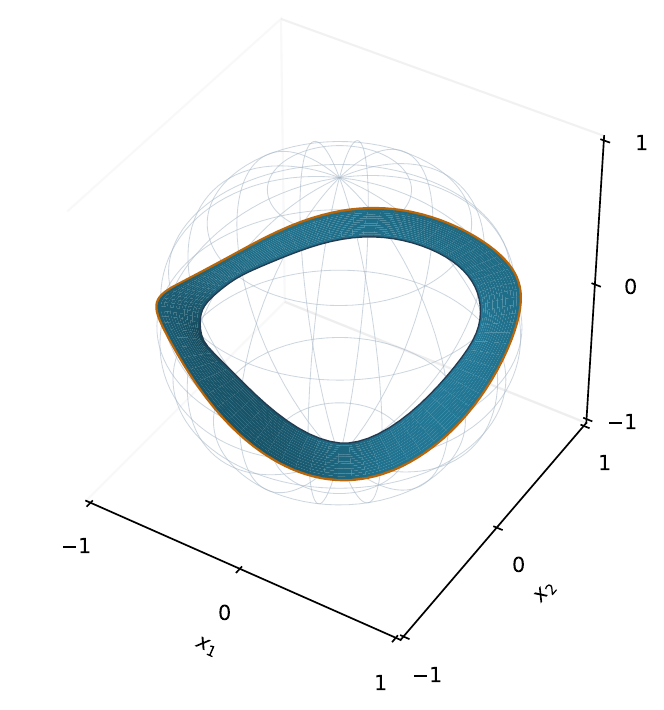}
\caption{A numerical DPW reconstruction of a minimal collar whose ideal
boundary curve has no symmetry, with transverse datum $\zeta=2\varPsi$. The gold boundary lies
on the unit sphere; the dark inner edge is an artificial truncation.
This example uses prescribed analytic data without a symmetry reduction.}
\label{fig:mixed-boundary}
\end{figure}

To illustrate the construction beyond equivariant examples, prescribe
\[
 \begin{gathered}
 \beta(u)=(\cos \Theta(u)\cos u,\cos \Theta(u)\sin u,\sin \Theta(u)),\\
 \Theta(u)=0.17\sin2u+0.10\cos3u+0.06\sin(u+0.4).
 \end{gathered}
\]
It is an embedded analytic curve: $\cos\Theta>0$, so longitude gives its
parameter, and its speed never vanishes. No rotational or reflection
symmetry is imposed. We use the unit-speed lift
$\mathcal Y=(1,0,\beta)/|\beta'|$ and take $\zeta=2\varPsi$, where
$\varPsi$ is the unit section of $\mathcal V^\perp$ selected by the orientation
of the spherical curve. Thus the transverse coefficient in the boundary potential is
$\gamma_1=g_1-2\sqrt{-1}$. Figure~\ref{fig:mixed-boundary} shows the reconstructed
collar for $0\leq u\leq2\pi$ and $0\leq v\leq0.25$.

By Proposition~\ref{prop:equivariance}, the nonzero datum $\zeta=2\varPsi$
breaks reflection equivariance across the sphere at infinity.

\subsection{Continuation across conformal infinity}\label{ex:two-sided}
The preceding DPW examples can be continued with the same data
through $v=0$.
To display both sides in a single conformal chart,
write the lift as $Y=(Y_0,Y_1,Y_2,Y_3,Y_4)$ and use
stereographic coordinates
\[
 p=\frac{(Y_2,Y_3,Y_4)}{Y_0+Y_1},\qquad
 |p|^2=\frac{Y_0-Y_1}{Y_0+Y_1}.
\]
The sphere at infinity is $|p|=1$. The two signs of $Y_1$ give the
inside and outside, each equipped with hyperbolic metric
$4|dp|^2/(1-|p|^2)^2$. Unlike the ball coordinates used in the
preceding figures, this chart retains the distinction between the
two hyperbolic regions.

\begin{figure}[!ht]
\centering
\includegraphics[width=.84\textwidth]{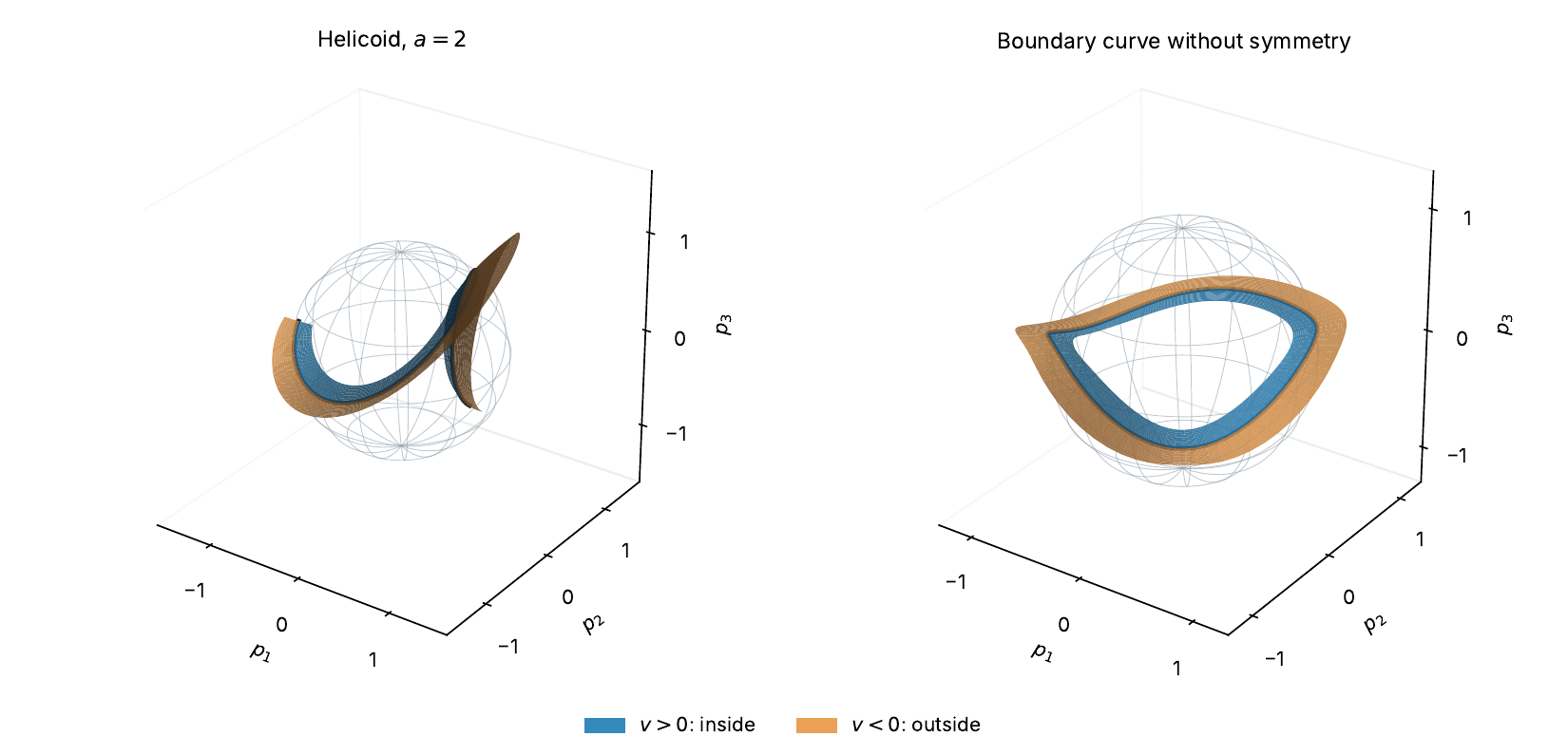}
\caption{Two-sided DPW continuations in a single
stereographic chart. Blue and orange show the inside and outside
of the unit sphere; black marks the common ideal boundary.
Left: the helicoid with $a=2$. Right: the boundary curve without symmetry, with
$\zeta=2\varPsi$. Each panel is one analytic Willmore immersion across
the sphere, with hyperbolic minimal pieces on its two sides.}
\label{fig:two-sided}
\end{figure}

Figure~\ref{fig:two-sided} shows the helicoid and the example without
symmetry for $-0.2\leq v\leq0.2$. Both signs of $v$ are reconstructed
from the same boundary potential. For the helicoid, $\zeta=0$, so
Proposition~\ref{prop:equivariance} identifies the two sides by
reflection in the sphere at infinity, represented here by inversion
$p\mapsto p/|p|^2$. For the boundary curve without symmetry, $\zeta=2\varPsi$, the negative
side is computed directly, rather than imposed by reflection.
The analytic immersion across $v=0$ and hyperbolic minimality on
both sides follow from Theorem~\ref{thm:data}; the figure displays
finite collars of these germs. Their outer edges are parameter
truncations. A compact example is constructed in Section~\ref{sec:reflected-torus}.

\section{\texorpdfstring{A family of reflected Willmore tori in $\mathbb S^4$}{A family of reflected Willmore tori in S4}}
\label{sec:reflected-torus}

The boundary construction produces an infinite sequence of compact
examples. Their two boundary curves are non-round orbits in
$\mathbb S^3$, and the normalized data satisfy $\zeta=0$ along both.
The case with rotation frequencies $1$ and $2$ was found by applying
the DPW construction to
\[
 \beta_r(t)=(r\cos t,r\sin t,\sqrt{1-r^2}\cos2t,
 \sqrt{1-r^2}\sin2t),\qquad 0<r<1,
\]
and numerically searching for a second reflecting boundary. The value
$r\simeq0.89442719$ suggested $r=2/\sqrt5$ and led to an explicit
formula. Replacing the second frequency by an integer $k\ge2$ gives
the family below. Its global properties follow from the exact formula.

\noindent\textbf{An obstruction in dimension three.}
The reflection construction has a dimension-dependent obstruction:
in $\mathbb S^3$ it cannot close to an immersed torus.

\begin{Proposition}[No reflected minimal torus in $\mathbb S^3$]
\label{prop:no-reflected-S3}
Let $E=\{p\in\mathbb S^3:p_1=0\}$ and let $R$ be reflection in $E$.
There is no real analytic immersion $f:T^2\to\mathbb S^3$ with the following properties:
\begin{enumerate}
\item $x=p_1\circ f$ has $0$ as a regular value and $x^{-1}(0)$ is nonempty;
\item on $\{x\ne0\}$, $f$ is minimal for the hyperbolic metric
$p_1^{-2}g_{\mathbb S^3}$;
\item along each component of $x^{-1}(0)$, the two surface germs are
related by $R$, with the induced reflection fixing that component pointwise.
\end{enumerate}
In particular, the analytic double of a compactified hyperbolic minimal
annulus under reflection in its ideal boundary cannot be an immersed torus
in $\mathbb S^3$. No embeddedness assumption is needed.
\end{Proposition}
\begin{proof}
Give $T^2$ its induced conformal structure and choose a global unit normal
$N$ to $f$ in $\mathbb S^3$. Write $h$ for its spherical second fundamental
form, $H=\frac12\operatorname{tr}h$, and
$\mathcal Q_{\mathrm S}=h(\partial_z,\partial_z)\,dz^2$ for its $(2,0)$ part.
The conformal change of mean curvature gives
\begin{equation}\label{eq:S3-minimal-relation}
 N(p_1)=-xH
\end{equation}
on both sides and, by analyticity, at the boundary as well.
Thus $N(p_1)=0$ there, so the surface meets $E$ orthogonally.

Locally along a boundary component choose conformal coordinates $z=u+iv$
in which $u$ is boundary arclength, $v=0$ is the boundary, and the
induced reflection is $(u,v)\mapsto(u,-v)$. Such coordinates follow by
straightening the analytic fixed curve and analytically extending its
arclength parameter. Choose $v$ so that $x_v=1$ on the boundary.
Writing $f^*g_{\mathbb S^3}=e^{2\omega}|dz|^2$, we have
$\omega=\omega_u=\omega_v=0$ there: the first two equalities follow from
arclength, and the last from reflection. Also $f_v=(1,0,0,0)$ along
$v=0$, viewed in $\mathbb R^4$.
The normal obeys $N(u,-v)=R N(u,v)$, since both the domain reflection
and the ambient reflection reverse orientation. Consequently
$h_{uu}$ and $h_{vv}$ are even in $v$, while $h_{uv}$ is odd.
Differentiating \eqref{eq:S3-minimal-relation} in $v$ at the boundary
gives $h_{vv}=H$; here the Hessian of $p_1$ on $\mathbb S^3$ is
$-p_1g_{\mathbb S^3}$. It follows that
\[
 h_{uu}=h_{vv}=H=k_g(u),\qquad h_{uv}=0,
\]
where $k_g$ is the signed geodesic curvature of the boundary in $E$,
computed with the normal $N$. In particular $\mathcal Q_{\mathrm S}$ vanishes there.

The quadratic differential
\[
 \mathcal Q=\mathcal Q_{\mathrm S}/x
\]
therefore extends real analytically across $x=0$, since $dx\ne0$.
On each side it is, up to the constant sign of $x$, the Hopf differential
of a hyperbolic minimal surface, and hence is holomorphic. Its analytic
extension is consequently a holomorphic quadratic differential on $T^2$.
At the boundary all Christoffel symbols of the chosen conformal metric
vanish. Codazzi and the parity just established give
\[
 \partial_vh_{uv}=\partial_uh_{vv}=k_g'(u),\qquad
 \partial_v(h_{uu}-h_{vv})=0.
\]
Since $h(\partial_z,\partial_z)=(h_{uu}-h_{vv}-2i h_{uv})/4$ and $x_v=1$,
we obtain the boundary identity
\begin{equation}\label{eq:S3-boundary-Hopf}
 \mathcal Q\big|_{v=0}=-\frac{i}{2}k_g'(u)\,du^2.
\end{equation}
Each component of $x^{-1}(0)$ is a closed regular curve in the parameter
torus. Its signed curvature is periodic, even when its image has
self-intersections, and thus $k_g'$ vanishes somewhere. Hence
$\mathcal Q$ has a zero. A nonzero holomorphic quadratic differential on
a torus has no zeros, so $\mathcal Q\equiv0$.
It follows that $h^\circ\equiv0$ on the whole torus. The connected
immersion is therefore contained in a round $2$-sphere. It would be a
local diffeomorphism from the compact torus onto that sphere, hence a
covering map, which is impossible. This proves the proposition.
\end{proof}

This obstruction concerns reflection doubles, not arbitrary smooth
continuations across conformal infinity. It therefore does not exclude
the immersed Babich--Bobenko tori. The step using an extremum of the
scalar boundary curvature is specific to codimension one; it does not
apply to a vector-valued normal second fundamental form in higher codimension.

\needspace{6\baselineskip}
\noindent\textbf{The explicit family in $\mathbb S^4$.}

\begin{Proposition}\label{prop:reflected-torus}
For an integer $k\ge2$, put $\ell_k(s)=\sqrt{k^2-1+\cos^2s}$.
For $s,t\in\mathbb R/2\pi\mathbb Z$, define
\begin{equation}\label{eq:reflected-torus}
 f_k(s,t)=\frac{(\sqrt2\sin s,\ell_k(s)\cos t,\ell_k(s)\sin t,
 \cos s\cos kt,\cos s\sin kt)}{\sqrt{k^2+1}}.
\end{equation}
This is a real analytic embedded Willmore torus in $\mathbb S^4$.
Writing $p_0$ for its first component, its portions $p_0>0$ and $p_0<0$
are complete minimal annuli for the hyperbolic metrics
$g_{\mathbb S^4}/p_0^2$ on the two hemispheres, interchanged by reflection
in $p_0=0$. Their ideal-boundary curves are
\[
 \beta_{k,\pm}(t)=\frac1{\sqrt{k^2+1}}
 (k\cos t,k\sin t,\pm\cos kt,\pm\sin kt).
\]
The image is not contained in any round $\mathbb S^3\subset\mathbb S^4$,
and neither annulus lies in a totally geodesic $\mathbb H^3$.
The tori for distinct integers $k\ge2$ are not M\"obius equivalent.
\end{Proposition}
\begin{proof}
Abbreviate $\ell_k$ to $\ell$ and put
\[
 p_0=\frac{\sqrt2\sin s}{\sqrt{k^2+1}},\qquad
 p_1=\frac{\ell}{\sqrt{k^2+1}},\qquad
 p_2=\frac{\cos s}{\sqrt{k^2+1}}.
\]
Then $p_0^2+p_1^2+p_2^2=1$ and
\begin{equation}\label{eq:torus-metric}
 f_k^*g_{\mathbb S^4}=\mathcal G(s)
 \left(\frac{ds^2}{\ell(s)^2}+dt^2\right),\qquad
 \mathcal G(s)=\frac{k^2-1+(k^2+1)\cos^2s}{k^2+1}>0.
\end{equation}
Since $p_1>0$, the first rotating pair determines $t$ modulo $2\pi$;
the other coordinates then determine $\sin s$ and $\cos s$.
Thus $f_k$ is an injective immersion of a compact torus, hence an embedding.

Define $v$ by $dv=ds/\ell(s)$ and $v(0)=0$, and denote $v$ derivatives
by dots. Direct differentiation gives
\[
\begin{gathered}
 \dot p_0^2+\dot p_1^2+\dot p_2^2=\mathcal G=p_1^2+k^2p_2^2,\\
 p_0\ddot p_1-2\dot p_0\dot p_1=p_0p_1,\qquad
 p_0\ddot p_2-2\dot p_0\dot p_2=k^2p_0p_2,\qquad
 p_0\ddot p_0-2\dot p_0^2=-2\mathcal G.
\end{gathered}
\]
On $p_0>0$, the hyperboloid lift \eqref{eq:projection}, in
$e_1^\perp\cong\mathbb R^{4,1}$, is
\[
 x=\frac1{p_0}(1,p_1\cos t,p_1\sin t,p_2\cos kt,p_2\sin kt).
\]
It has metric $(\mathcal G/p_0^2)(dt^2+dv^2)$ and satisfies
$x_{tt}+x_{vv}=2(\mathcal G/p_0^2)x$, proving minimality.
For $p_0<0$, \eqref{eq:projection} gives $-x$.
The hyperbolic metrics are complete because $p_0$ vanishes simply at
each boundary and \eqref{eq:torus-metric} remains nondegenerate.
Reflection sends $f_k(s,t)$ to $f_k(-s,t)$, and also reflects across
$s=\pi$. The annuli therefore fit analytically at both boundaries.
Conformal invariance of the Willmore equation gives that equation away
from $p_0=0$, and continuity gives it everywhere.

Fourier independence in $t$, followed by variation of $s$, shows that
the functions
\[
 1,\quad\sin s,\quad\ell(s)\cos t,\quad\ell(s)\sin t,\quad
 \cos s\cos kt,\quad\cos s\sin kt
\]
are linearly independent. Hence the image lies in no affine hyperplane
of $\mathbb R^5$ and no round $\mathbb S^3$.
Likewise neither $\beta_{k,\pm}$ lies in an affine hyperplane section
of $\mathbb S^3$, excluding a totally geodesic $\mathbb H^3$.
The M\"obius inequivalence follows from the strictly increasing energies
computed below.
\end{proof}

\noindent\textbf{Identification of the boundary potential.}\par\noindent
In coordinates $(Y_0,\ldots,Y_5)$ let $e=(0,1,0,0,0,0)$ and let $R_t$
rotate the $(Y_2,Y_3)$ and $(Y_4,Y_5)$ planes through $t$ and $kt$.
Along $s=0$ the speed is $\sqrt2 k/\sqrt{k^2+1}$, and the canonical lift is
\[
 \mathcal Y(t)=\frac1{\sqrt2 k}
 (\sqrt{k^2+1},0,k\cos t,k\sin t,\cos kt,\sin kt).
\]
Set $\widehat{\mathcal Y}=\mathcal Y''+\tfrac{k^2+1}{4}\mathcal Y$
and $\varPsi_j(t)=R_t\varPsi_j(0)$, where
\[
\begin{split}
 \varPsi_1(0)&=\left(\frac{k^2-1}{2k},0,
 \frac{\sqrt{k^2+1}}2,0,-\frac{\sqrt{k^2+1}}{2k},0\right),\\
 \varPsi_2(0)&=(0,0,0,-1/\sqrt2,0,1/\sqrt2).
\end{split}
\]
These are orthonormal conformal normals with the orientation making
the boundary frame lie in $SO^+(1,5)$. Differentiation gives
\begin{equation}\label{eq:torus-potential-data}
\begin{gathered}
 \mathfrak q=\frac{k^2+1}{2},\qquad \rho=-\frac{k^2+1}{4},\qquad
 \gamma=\begin{pmatrix}0\\-(k^2-1)/2\end{pmatrix},\\
 d_1=\begin{pmatrix}0&\sqrt{(k^2+1)/2}\\-\sqrt{(k^2+1)/2}&0\end{pmatrix},
 \qquad\mathcal C=\operatorname{diag}(0_2,d_1).
\end{gathered}
\end{equation}
With \eqref{eq:Bboundary} and \eqref{eq:boundarypotential}, these
constants specify the DPW potential. The convention is
$(d_1)_{ji}=\langle\varPsi_i',\varPsi_j\rangle$, with row $j$ and column $i$.
For the explicit immersion, $Y=(1,f_k)/\sqrt{\mathcal G}$ in the
coordinate $t+\sqrt{-1}v$ satisfies $Y_v=e$ at $s=0$.
Its conformal Gauss map and normalized companion along the boundary are
those above.
Choose the companion by the Riccati equation with these boundary values.
Reflection preserves those values and that equation, so uniqueness makes
$\widehat Y_v$ anti-invariant on the boundary. Since $V^\perp\subset e^\perp$
is fixed by the reflection, its normal projection is zero.
Thus $\zeta=0$, and normalized Bj\"orling uniqueness identifies $f_k$
with the DPW germ.
 The exact formula supplies its global extension and
the second reflecting boundary at
\[
 v_{*,k}=\int_0^\pi\frac{ds}{\sqrt{k^2-1+\cos^2s}}.
\]

\noindent\textbf{Geometric comparison and energy.}
This gives explicit higher-dimensional analogues of the decomposition of the
Babich--Bobenko tori into minimal surfaces in $\mathbb H^3$ \cite{Ba-Bo}; fullness excludes
M\"obius equivalence to any torus contained in a round $\mathbb S^3$.
The tori are not M\"obius equivalent to homogeneous tori, where
homogeneous means that a subgroup of the round sphere's isometry group
acts transitively on the surface. Indeed, the curves $s=0,\pi$ are
umbilic by their identification with the boundary construction in
Theorem~\ref{thm:data}. Umbilicity is M\"obius invariant. A homogeneous
surface with an umbilic point is therefore totally umbilic, and hence
contained in a round $2$-sphere, contradicting the fullness of $f_k$.

Each oriented normal bundle is trivial, since its Euler number is the
self-intersection number and $H_2(\mathbb S^4;\mathbb Z)=0$.
None is superconformal: at $(s,t)=(\pi/2,0)$, in the orthonormal frame
obtained from $\partial_s,\partial_t$, put $\mathcal E_1=(\mathrm{II}_{11}-\mathrm{II}_{22})/2$ and
$\mathcal E_2=\mathrm{II}_{12}$ for the spherical second fundamental form. Then
\[
 \langle\mathcal E_1,\mathcal E_2\rangle=0,\qquad |\mathcal E_1|^2=\frac{(k^2+1)^2}{2(k^2-1)},\qquad
 |\mathcal E_2|^2=\frac{k^2(k^2+1)}{k^2-1}.
\]
The unequal lengths exclude a circular curvature ellipse and thus exclude
twistor projections of holomorphic curves in $\mathbb{CP}^3$, including
the isotropic examples of \cite[Section 5]{Wang-Sn}.
The tori $f_k$ are not minimal for the round metric of $\mathbb S^4$,
since $H\ne0$ by the formula for $|H|^2$ below. Thus they are not
congruent to the $\mathbb S^1$-equivariant minimal tori of Ferus and Pedit
\cite{FerusPedit1990}; this observation alone does not exclude
M\"obius equivalence. We have not
found the tori $f_k$ in the literature; see the Introduction for their
relation to known Willmore tori. We do not attempt a classification
of $(1,k)$-equivariant reflected tori here; see, however,
Proposition~\ref{prop:transversality}.

\begin{Corollary}\label{coro:torus-energy}
With $H=\tfrac12\operatorname{tr}\mathrm{II}$ and
$\mathcal W(f_k)=\int_{T^2}(1+|H|^2)\,dA$, one has
\begin{equation}\label{eq:torus-energy}
 \mathcal W(f_k)=4\pi\left\{2kE(k^{-2})
       -\frac{k^2-1}{k}K(k^{-2})\right\}.
\end{equation}
These energies are strictly increasing in $k\ge2$.
\end{Corollary}
\begin{proof}
The conformal change to the hyperbolic metric gives
$H=-\mathbf e_{\mathrm{ht}}^{\perp}/p_0$ in the sphere, where
$\mathbf e_{\mathrm{ht}}=(1,0,0,0,0)\in\mathbb R^5$ and $\perp$ denotes
the spherical normal projection.
Using \eqref{eq:torus-metric} gives
\[
 |H|^2=\frac{(k^2-1)^2}{2(k^2-1+(k^2+1)\cos^2s)},\qquad
 \mathcal W(f_k)=\pi\int_0^{2\pi}
 \frac{k^2-1+2\cos^2s}{\sqrt{k^2-1+\cos^2s}}\,ds.
\]
Using $k^2-1+\cos^2s=k^2(1-k^{-2}\sin^2s)$ proves
\eqref{eq:torus-energy}, with the parameter convention for $K$ and $E$ stated in the Introduction.
For $d=k^2-1>0$,
\[
 \frac{\partial}{\partial d}\frac{d+2\cos^2s}{\sqrt{d+\cos^2s}}
 =\frac{d}{2(d+\cos^2s)^{3/2}}>0,
\]
which proves strict monotonicity.
\end{proof}
For $k=2$, \eqref{eq:torus-energy} gives
$\mathcal W(f_2)\simeq41.9870503577\simeq13.3648932206\pi$.
Independent integration of $\tfrac12|\mathrm{II}^\circ|^2$ gives the same value,
as required by the Gauss equation and Gauss--Bonnet for a torus.

\subsection{Local uniqueness of the reflected member}
\label{sec:transversality}
For fixed $k\ge2$, consider the boundary curves
\[
 \beta_{r,k}(t)=(r\cos t,r\sin t,\sqrt{1-r^2}\cos kt,
 \sqrt{1-r^2}\sin kt),\qquad 0<r<1,
\]
with transverse datum $\zeta=0$. Put $r_k=k/\sqrt{k^2+1}$.
The reflection in the two sine coordinates and equivariance imply that
these germs have real profiles
\[
 (p_0,p_1\cos t,p_1\sin t,p_2\cos kt,p_2\sin kt).
\]
Near their second ideal boundary use $x=p_0>0$ and the branch
$\phi=\arg(p_1+\sqrt{-1}p_2)$ with $p_1>0$.
Denote the coefficient of $x^3$ in $\phi(x)$ by $D_k(r)$.

\begin{Proposition}[Transversality of the second reflection]
\label{prop:transversality}
For every integer $k\ge2$, $D_k$ is well-defined and real analytic in a
neighborhood of $r_k$, and
\[
 D_k(r_k)=0,\qquad D_k'(r_k)>0.
\]
Consequently, in this neighborhood the germ with $\zeta=0$ at its first
boundary has a reflecting second boundary if and only if $r=r_k$.
\end{Proposition}
\begin{proof}
We first justify continuation and the definition of $D_k$ using the
second-order profile equation. In the region $p_1>0$, the circle action
is free. Simultaneous conjugation of the two rotating complex coordinates
induces an isometric involution of the orbit space. The image of the real
$\mathbb S^2$ slice is a component of its fixed-point set and is therefore
totally geodesic, also for the metric weighted by the length of the orbits. Reducing the
area functional by the circle action thus identifies minimal profiles
with unparametrized geodesics of
\begin{equation}\label{eq:orbit-area-metric}
 \bar g=\frac{\mathcal G}{x^4}g_{\mathbb S^2}
       =\frac{a_k(\phi)}{x^4}\{dx^2+b(x)d\phi^2\},\qquad
 a_k(\phi)=\cos^2\phi+k^2\sin^2\phi,\quad b(x)=(1-x^2)^2,
\end{equation}
where $\mathcal G=p_1^2+k^2p_2^2$. On $x>0$ this is a regular geodesic
ODE. Near a boundary, its graph equation is
\begin{equation}\label{eq:profile-graph}
 \phi''+\left(-\frac2x+\frac{b'}b\right)\phi'
 +\left(-\frac{2b}x+\frac{b'}2\right)(\phi')^3
 -\frac{a_k'(\phi)}{2a_k(\phi)b}\{1+b(\phi')^2\}=0.
\end{equation}
Its indicial exponents are $0$ and $3$. We make the analytic boundary
parameterization explicit to handle this resonance.
Put $\chi(\phi)=a_k'(\phi)/(2a_k(\phi))$ and introduce
$q=\phi'/x=-\chi(\phi)+x\vartheta$. Equation~\eqref{eq:profile-graph}
is equivalent for $x\ne0$ to the regular analytic system
\begin{equation}\label{eq:regular-boundary-system}
\begin{split}
 \phi'&=xq,\qquad q=-\chi(\phi)+x\vartheta,\\
 \vartheta'&=\chi'(\phi)q+
 \frac{\chi(\phi)(2-x^2)}{(1-x^2)^2}
 +\frac{4q}{1-x^2}+2(1-x^2)q^3+\chi(\phi)q^2.
\end{split}
\end{equation}
Primes on $\chi$ denote differentiation in its argument.
For arbitrary nearby $(\alpha,\delta)$, the initial conditions
$\phi(0)=\alpha$, $\vartheta(0)=3\delta$ therefore give a unique jointly
analytic family
\[
 \phi(x;\alpha,\delta)=\alpha-\tfrac12\chi(\alpha)x^2+
 \delta x^3+O(x^4).
\]
Conversely, any analytic solution of \eqref{eq:profile-graph} has this
form and gives analytic $q,\vartheta$. Reflection $x\mapsto-x$ replaces
$\delta$ by $-\delta$; uniqueness shows that the boundary is reflecting
exactly when $\delta=0$.

At the first boundary the data are $(\alpha,\delta)=(\arccos r,0)$.
Continue from a small fixed $x=\varepsilon>0$ through the compact
interior part of the reference annulus using the regular geodesic ODE.
For $r$ near $r_k$, the return to $x=\varepsilon$ on the second branch
persists transversely, and its position and slope depend analytically
on $r$. Near the reference second boundary, the map
\[
 (\alpha,\delta)\longmapsto
 \bigl(\phi(\varepsilon;\alpha,\delta),
       \phi'(\varepsilon;\alpha,\delta)\bigr)
\]
has Jacobian determinant $3\varepsilon^2+O(\varepsilon^3)\ne0$ for
sufficiently small $\varepsilon$. The analytic inverse function theorem
matches the continued interior solution to a unique boundary germ.
Consequently it reaches $x=0$, and $D_k(r)=\delta(r)$ is real analytic.

The interior stays in $x>0$, while both boundary collars are graphs in
$x$, so this is the second ideal boundary. These are the prescribed
Bj\"orling germs by their uniqueness.

It remains to compute the sign of its derivative. On the reference
profile $f_k$ set $c=\cos s$ and
\[
 d=k^2-1,\qquad L_k=d+c^2,\qquad N_k=d+(k^2+1)c^2.
\]
The function $U=p_1^2-p_2^2$ is constant on this profile, with value
$d/(k^2+1)$. Consequently its first variation $y=\delta U$ is independent
of tangential reparametrizations. The normal Jacobi equation of
\eqref{eq:orbit-area-metric}, written for $y$, is
\begin{equation}\label{eq:transverse-jacobi}
 \mathscr J y:=y''+P_k y'-Q_k y=0,\qquad
 P_k=\frac{c}{1-c^2}+\frac{c}{L_k}-\frac{2(k^2+1)c}{N_k},\quad
 Q_k=\frac{2(k^2+1)c^2}{(1-c^2)N_k}.
\end{equation}
Here and below primes in this calculation denote $c$ derivatives.
To verify this reduction, the orbit arclength satisfies
$d\bar\ell/ds=N_k/[2(1-c^2)\sqrt{L_k}]$; the scalar normal displacement for
$\bar g$ is $(k^2+1)^{3/2}y/[4\sqrt2(1-c^2)]$.
The Gaussian curvature in the coordinates of
\eqref{eq:orbit-area-metric} is
\[
 \bar K=-\frac{2x^2}{(1-x^2)a_k}
 -\frac{x^4(k^2-1)(\cos^2\phi-k^2\sin^2\phi)}
 {(1-x^2)^2a_k^3}.
\]
Substitution in the normal equation
$\ddot j+\bar K j=0$ gives \eqref{eq:transverse-jacobi}.

Let $y_{\mathrm e},y_{\mathrm o}$ be its even and odd solutions normalized by
$y_{\mathrm e}(0)=1$, $y_{\mathrm e}'(0)=0$, $y_{\mathrm o}(0)=0$, $y_{\mathrm o}'(0)=1$.
The integrating factor is
\[
 w(c)=\frac{\sqrt{L_k}}{N_k\sqrt{1-c^2}},\qquad (wy')'=wQ_k y.
\]
Since $Q_k\ge0$, both $y_{\mathrm e}$ and $y_{\mathrm o}$ are positive on $(0,1)$ and increasing
there. At $c=1$ the indicial exponents are $0$ and $3/2$. Write
\[
 y(c)=A_y\left\{1+\frac{k^2+1}{k^2}(c-1)+O((1-c)^2)\right\}
       +B_y(1-c)^{3/2}\{1+O(1-c)\}.
\]
In particular $A_{\mathrm e},A_{\mathrm o}>0$. We claim that $B_{\mathrm e}>0$ and $B_{\mathrm o}<0$.
Use the analytic comparison functions $q_{\mathrm e}=N_k$ and $q_{\mathrm o}=c\sqrt{L_k}$.
Direct differentiation yields
\[
 \mathscr J q_{\mathrm e}=\frac{2(1-c^2)d^2(k^2+1)}{L_kN_k}>0,\qquad
 \mathscr J q_{\mathrm o}=-\frac{cd^2}{\sqrt{L_k}\,N_k}<0\quad(0<c<1).
\]
For $y=y_{\mathrm e},q=q_{\mathrm e}$, or $y=y_{\mathrm o},q=q_{\mathrm o}$, integration gives
\begin{equation}\label{eq:jacobi-green}
 [w(yq'-qy')]_0^1=\int_0^1 wy\,\mathscr Jq\,dc
                  =\frac{3q(1)}{4k\sqrt2}B_y.
\end{equation}
The contribution at $0$ vanishes by parity, and the endpoint formula
follows from the displayed expansion. Both integrals converge.
Their strict signs prove the claim.

The first boundary is $c=1$, the second $c=-1$.
A variation reflecting at the first has the form
$y=\mathfrak a y_{\mathrm e}+\mathfrak b y_{\mathrm o}$ with
$\mathfrak b=-\mathfrak a B_{\mathrm e}/B_{\mathrm o}$. Its coefficient of the singular branch $(1+c)^{3/2}$ at the second
boundary is therefore $2\mathfrak a B_{\mathrm e}$, which is nonzero unless the
variation vanishes. For variation with respect to $r$,
$y(1)=4r_k$, so
\[
 \mathfrak a=\frac{4r_k}{A_{\mathrm e}-(B_{\mathrm e}/B_{\mathrm o})A_{\mathrm o}}>0.
\]
Finally, at the second boundary
$\partial_\phi U=4k/(k^2+1)$ and
$x^2=2(1-c^2)/(k^2+1)$. Terms analytic in $c+1$ give only even powers
of $x$. Converting this coefficient into the cubic coefficient $\delta$ in $x$ yields
\begin{equation}\label{eq:shooting-positive-derivative}
 D_k'(r_k)=\frac{(k^2+1)^2}{4}
 \frac{B_{\mathrm e}}{A_{\mathrm e}-(B_{\mathrm e}/B_{\mathrm o})A_{\mathrm o}}>0.
\end{equation}
The explicit immersion gives $D_k(r_k)=0$.
 Local uniqueness follows
from the inverse function theorem.
\end{proof}
\begin{Remark}[Numerical exploration of the boundary family]\label{rm:shooting}
Proposition~\ref{prop:transversality} proves local uniqueness for every
$k\ge2$. The numerical exploration for $k=2,\dots,6$ also examined
$80$ values of $r$ in $[0.02,0.999]$, spaced logarithmically towards $1$.
The sampled values of $D_k$ exhibited exactly one sign change, whose
numerically located zero agreed with $r_k=k/\sqrt{k^2+1}$ to within
$8\times10^{-6}$. All tested profiles reached a second ideal boundary.
A full recomputation using intrinsic profile coordinates and the regular
boundary system \eqref{eq:regular-boundary-system}, instead of polynomial
extrapolation for the cubic coefficient, reproduced the same sampled
sign pattern. The computation records and code are available from the authors upon request.
These observations support uniqueness over the explored range, in
addition to the proved local result. A finite grid does not exclude
additional zeros between sample points or outside that range; global
uniqueness in $0<r<1$ remains open here.
\end{Remark}

\appendix

\section{\texorpdfstring{The DPW method for Willmore surfaces in $\mathbb S^n$}{The DPW method for Willmore surfaces in Sn}}\label{app:DPW}
This appendix fixes the conventions used in the paper for the conformal
geometry of surfaces in $\mathbb S^n$ and for the loop-group (DPW)
construction of Willmore surfaces. Sections~\ref{sbsc:conformal}--\ref{sbsc:extended}
follow \cite{BKW:Gauss}, and Section~\ref{sbsc:DPW} follows
\cite{Helein,BW}. Only the parts used in the paper are included. For the
DPW approach via the conformal Gauss map and a survey of the loop-group
theory of Willmore surfaces, see \cite{DoWa12,DoWaSurvey}.

\subsection{\texorpdfstring{Conformal Gauss maps, $\LL$-lifts and the Riccati equation}{Conformal Gauss maps, L-lifts and the Riccati equation}}\label{sbsc:conformal}\label{sbsc:Riccati}
 Let $y:M\to\mathbb S^n$ be a conformal immersion of a Riemann surface,
 let $z$ be a complex coordinate on $U\subset M$, and let
 $Y:U\to\mathcal C^{n+1}_+$ be a lift of $y$, that is, $[Y]=[(1,y)]$.
 Conformality of $y$ means $\langle Y_z,Y_z\rangle=0$ and
 $\langle Y_z,Y_{\bar z}\rangle>0$, where $\la\,,\,\ra$ also denotes the
 complex bilinear extension of the inner product. The \emph{canonical
 lift} is normalized by $\langle Y_z,Y_{\bar z}\rangle=\frac12$, that is,
 $|dY|^2=|dz|^2$.
 The Lorentzian four-plane bundle
\[
 V = \operatorname{span}\left\{ Y, \, \Re Y_z,\, \Im Y_z,\, Y_{z \bar z}  \right\}
\]
 does not depend on the choice of the lift or of the coordinate, and the map
 \begin{equation}\label{eq:V}
 V: M \to \Grf
 \end{equation}
 is the \textit{conformal Gauss map} of $y$.
 Let $N\in\Gamma(V)$ be the unique section with $\langle N,N\rangle=0$,
 $\langle N,Y\rangle=-1$ and $\langle N, Y_z\rangle= \langle N, Y_{\bar z}\rangle=0$.
 For the canonical lift \cite{BPP,Ma},
\begin{equation}\label{eq:structure}
 Y_{zz}=-\frac s2Y+\k,\qquad
 Y_{z\bar z}=-\langle\k,\bar\k\rangle Y+\frac12N,\qquad
 N_z=-2\langle\k,\bar\k\rangle Y_z-sY_{\bar z}+2D_{\bar z}\k,
\end{equation}
 where $\k\in\Gamma(V^\perp_{\mathbb C})$ is the Hopf differential, $s$ is the
 Schwarzian derivative of $y$ with respect to $z$, and $D$ is the normal
 connection on $V^\perp$. The Willmore equation reads
\begin{equation}\label{eq:Willmore-classical}
 D_{\bar z}D_{\bar z}\k+\frac{\bar s}2\k=0.
\end{equation}

 A \emph{Lorentzian $2$-plane lift}, or \emph{$\LL$-lift}, of $y$ is a map
 $Z:M\to\Gr$ with $\mathbb R Y(p) \subset Z(p) \subset V(p)$ for all
 $p \in M$ \cite{Helein}. We write $Z=[Y\wedge\widehat Y]$ with
 $\widehat Y\in\Gamma(V)$, $\langle\widehat Y,\widehat Y\rangle=0$ and
 $\langle\widehat Y,Y\rangle=-1$; we call $\widehat Y$ the \emph{companion}
 of $Y$. Define $\mu:U\to\mathbb C$ by
 \begin{equation}\label{eq:Yhat}
 \widehat Y = N + \bar \mu  Y_z + \mu  Y_{\bar z}
                + \frac12 |\mu|^2 Y.
\end{equation}
 Differentiating \eqref{eq:Yhat} and using \eqref{eq:structure}, we obtain
\[
 \widehat Y_z = \frac{\mu}2 \widehat Y
 + \theta \left(Y_{\bar z} + \frac{\bar \mu}2 Y\right)
 + \rho \left(Y_{z} + \frac{\mu}2 Y \right)
 +  L,
\]
 where
\begin{align}
\label{eq:thetarhozeta1} \theta &= \mu_z - \frac12{\mu^2}-s,  \\
\label{eq:thetarhozeta2} \rho &= \bar \mu_z - 2 \langle \k, \overline \k \rangle,  \\
\label{eq:thetarhozeta3} L&=  2 D_{\bar z}\k + {\bar \mu \k} \in \Gamma(V_{\mathbb C}^{\perp}).
\end{align}
 A direct computation gives
\begin{equation}\label{eq:conformal}
 \langle d Z, dZ\rangle = \theta dz^2 + \frac12(\rho + \bar \rho)
(d z d \bar z + d \bar z d z) + \bar \theta d\bar z^2 .
\end{equation}
 Thus $Z$ is \emph{conformal} if and only if $\theta=0$, that is, $\mu$
 solves the \emph{Riccati equation}
  \begin{equation}\label{eq:Riccati}
  \mu_z - \frac12{\mu^2}-s=0.
 \end{equation}
 Local solutions exist \cite[Lemma 2.3]{BKW:Gauss}.

\subsection{The adapted frame}\label{sbsc:frame}
 From now on $\mu$ solves \eqref{eq:Riccati}.
 Let $\{\varPsi_1, \dots, \varPsi_{n-2}\}$ be an orthonormal frame of
 $V^{\perp}$, oriented so that the frame \eqref{eq:adaptedframe} below lies
 in $\SOn$, and define $\gamma_{j}$, $k_j$ and $d_{ij}=-d_{ji}$ by
\begin{align}\label{eq:normalcomponent}
L =\sum_{j=1}^{n-2} \frac1{2}\gamma_j \varPsi_j, \quad
\k = \sum_{j=1 }^{n-2} \frac12 k_j \varPsi_j,\quad
 D_z \varPsi_i = \sum_{j= 1}^{n-2} \frac12d_{ji} \varPsi_j.
\end{align}
\begin{Proposition}[{\cite[Proposition 2.6]{BKW:Gauss}}]\label{Pp:Movingframe}
 Let $Y$ be the canonical lift of a conformal immersion $y$, let
 $Z = [Y \wedge \widehat Y]$ be a conformal $\LL$-lift, and put
 \begin{equation}\label{eq:P12}
 X^{\pm} = \frac1{\sqrt{2}} (\pm Y + \widehat Y), \quad
 P^{+} = \Re (2Y_{\bar z} +  \bar \mu Y), \quad
  P^{-} = \Im (2Y_{\bar z} +  \bar \mu Y).
\end{equation}
 With the normal frame of \eqref{eq:normalcomponent}, the frame
\begin{equation}\label{eq:adaptedframe}
 F = 
\left(
X^+, \,
 X^-,\, P^+, P^-, 
 \varPsi_1, \dots, \varPsi_{n-2}
\right)
: U \to \SOn
\end{equation}
 has Maurer--Cartan form $\alpha = F^{-1} d F=\alpha'+\overline{\alpha'}$,
 where the $(1,0)$-part is
\begin{equation}\label{eq:alphaprime}
 \alpha^{\prime} 
 = \begin{pmatrix}
 A & B^{\sharp} \\
 B   & C
 \end{pmatrix} dz, \quad B^{\sharp}= \di (1, -1)B^T,
\end{equation}
 with $A\in\mathfrak {so}(1,1, \mathbb C)$, $B\in M(n, 2, \mathbb C)$ and
 $C\in\mathfrak{so}(n, \mathbb C)$ given in terms of \eqref{eq:thetarhozeta2}
 and \eqref{eq:normalcomponent} by
\begin{align}\label{eq:A1}
 A &= \frac12 \begin{pmatrix}
 0 & \mu\\ \mu & 0
 \end{pmatrix} ,\\
\label{eq:B1}
 B &= 
\frac1{2 \sqrt{2}}
  \begin{pmatrix}
 \rho^+  &  \rho^-  \\
 \gamma& \gamma 
\end{pmatrix}, \quad \rho^{\pm} =  (\rho \pm 1)\begin{pmatrix} 1  \\ -\sqrt{-1}\end{pmatrix}, \quad 
\gamma = \begin{pmatrix} \gamma_1 \\ \vdots \\ \gamma_{n-2}\end{pmatrix},\\
 \label{eq:C}
 C &=  \frac12 
  \begin{pmatrix}
 0 & \sqrt{-1} \mu & - k^T \\
 -\sqrt{-1} \mu & 0 & - \sqrt{-1}k^T \\
 k  &  \sqrt{-1}k& d
\end{pmatrix}, \,
k = 
\begin{pmatrix}
k_1 \\
\vdots\\
k_{n-2}    
\end{pmatrix}, \,
d= (d_{ij}) \in \mathfrak{so}(n-2, \C).
\end{align}

\end{Proposition}
 We call $F$ in \eqref{eq:adaptedframe} the \emph{adapted frame}.

\begin{Corollary}\label{coro:Moving}
The identity 
 $B^T B =
 \frac12 \langle L, L \rangle \begin{pmatrix} 1 & 1 \\ 1 & 1 \end{pmatrix}$
  holds, where $L$ is the section in \eqref{eq:thetarhozeta3}.
  Moreover, by setting $B = (b_1\, b_2)$,
 $b_1 - b_2 \neq 0$ holds.
\end{Corollary}
\begin{proof}
Since $(1,-\sqrt{-1})(1,-\sqrt{-1})^T=0$, \eqref{eq:B1} gives
$B^TB=\frac18\gamma^T\gamma\,J_2$, and
$\frac18\gamma^T\gamma=\frac12\langle L,L\rangle$ by \eqref{eq:normalcomponent}.
Moreover $b_1-b_2=\frac1{\sqrt2}(1,-\sqrt{-1},0,\ldots,0)^T$.
\end{proof}

 A Willmore surface is called \emph{S-Willmore} if $D_{\bar z}\k$ is
 parallel to $\k$. By \cite[Lemma 3.2 and Proposition 3.5]{BKW:Gauss},
 $L=0$ holds if and only if $y$ is S-Willmore and $[\widehat Y]$ is its
 (possibly degenerate) dual surface. If $y$ is Willmore and
 $\langle L,L\rangle=0$, then $[\widehat Y]$ is an adjoint transform of $y$
 wherever it is immersed, and $B^TB=0$ in \eqref{eq:B1}; the $\LL$-lift is
 then called \emph{isotropic}.

\subsection{A Ruh--Vilms type theorem and the extended frame}\label{sbsc:extended}
 Let
\[
 G = \SOn, \quad K = \SOo \times {\rm SO}(n),
\]
and let $\sigma$ be the involution of $G$ given by
\begin{equation}\label{eq:sigma}
 \sigma(g) = SgS^{-1}, \quad S=\operatorname{diag}(-1,-1,1,\dots,1).
\end{equation}
 Then $K$ is the identity component of $\operatorname{Fix}(\sigma)$,
 $\Gr=G/K$, and $\mathfrak g=\mathfrak k\oplus\mathfrak p$ with
 $\mathfrak k=\ker(d\sigma-\mathrm{id})$ and
 $\mathfrak p=\ker(d\sigma+\mathrm{id})$.
 In \eqref{eq:alphaprime}, the blocks $A$ and $C$ form the $\mathfrak k$-part
 and the blocks $B^\sharp$ and $B$ form the $\mathfrak p$-part.
 For $\lambda \in \mathbb S^1$ put
\begin{equation}\label{eq:familyflat}
 \alpha^{\lambda} = \lambda^{-1} \alpha^{\prime}_{\mathfrak p} +
 \alpha_{\mathfrak k} +
\lambda \alpha^{\prime \prime}_{\mathfrak p},
\end{equation}
 where $\alpha_{\mathfrak k}$ and $\alpha_{\mathfrak p}$ are the
 $\mathfrak k$- and $\mathfrak p$-parts of $\alpha$. Thus
 $\alpha^1=\alpha$.

\begin{Theorem}[Theorem 3.1 in \cite{BKW:Gauss}]\label{thm:RuhVilms}
 Let $Y$ be the canonical lift of a conformal immersion $y :U \to \mathbb S^n$ and $Z = [Y \wedge \widehat Y]$ 
  a conformal $\LL$-lift.
 Then the following statements are equivalent$:$
\begin{enumerate}
 \item The surface is a Willmore surface.
 \item The section $L$
  in \eqref{eq:thetarhozeta3} satisfies $2 D_{\bar z} L- \bar \mu L=0$.
 \item The local $\LL$-lift $\Z$  is conformal harmonic.
 \item The family of connections $d + \alpha^{\lambda}$ in \eqref{eq:familyflat} 
 is flat for all $\lambda \in \mathbb S^1$.
\end{enumerate}
 \end{Theorem}
\begin{proof}[Proof of {\rm (1)$\Leftrightarrow$(2)}]
By \eqref{eq:thetarhozeta3} and the conjugate of \eqref{eq:Riccati},
\[
 D_{\bar z}L-\frac{\bar\mu}2L
 =2D_{\bar z}D_{\bar z}\k+\Bigl(\bar\mu_{\bar z}-\frac{\bar\mu^2}2\Bigr)\k
 =2\Bigl(D_{\bar z}D_{\bar z}\k+\frac{\bar s}2\k\Bigr),
\]
so (2) is the Willmore equation \eqref{eq:Willmore-classical}.
For the other equivalences see \cite[Theorem 3.1]{BKW:Gauss}.
\end{proof}

 Since $\alpha^{-\lambda}=d\sigma(\alpha^\lambda)$ and $\alpha^\lambda$ is real
 for $|\lambda|=1$, statement (4) gives, for a base point $z_*\in U$, a
 unique solution of $dF^\lambda=F^\lambda\alpha^\lambda$ with
 $F^\lambda(z_*)=I$, with values in the twisted loop group
\begin{equation}\label{eq:loopgroup}
 \Lambda G_{\sigma}= \left\{g: \mathbb S^1 \to G\mid g(-\lambda) = \sigma g(\lambda)\right\}.
\end{equation}
 The map
 \begin{equation}\label{eq:extended}
 F^{\lambda} : U \to  \Lambda G_{\sigma}
 \end{equation}
 is the \textit{extended frame} of $y$; it satisfies
 $F^{\lambda}|_{\lambda =1}=F(z_*)^{-1}F$.

\subsection{The DPW construction}\label{sbsc:DPW}
 Let $\Lambda G^{\mathbb C}_{\sigma}$ be the group of loops
 $g:\mathbb S^1\to G^{\mathbb C}$ with $g(-\lambda)=\sigma g(\lambda)$, and let
 $\Lambda^{+} G^{\mathbb C}_{\sigma}$ be the subgroup of loops that extend
 holomorphically to the unit disk. We use the Wiener completions of these
 loop groups, which are Banach Lie groups \cite{PS,DPW1998}. The real form
 $\Lambda G_\sigma$ consists of the loops with
 $\overline{g(1/\bar\lambda)}=g(\lambda)$ and values in $G$.
 Let $\Lambda^{+}_{B_{\mathrm{Iw}}} G^{\mathbb C}_{\sigma}$ be the
 subgroup of $\Lambda^{+} G^{\mathbb C}_{\sigma}$ whose value at
 $\lambda=0$ lies in
\[
   B_{\mathrm{Iw}}= \left\{ \begin{pmatrix} B_1 & 0 \\ 0 & B_2
	      \end{pmatrix}\;\Big|\;
\begin{array}{l}
B_1 = \begin{pmatrix} \cos t & \sqrt{-1}\sin t\\
\sqrt{-1}\sin t & \cos t \end{pmatrix}, \quad \mbox{$t \in [0, 2 \pi)$, and} \\
\mbox{$B_2$ belongs to the Iwasawa solvable subgroup of ${\rm SO}(n,\C)$}
\end{array}
\right\}.
\]
 Every element of $K^{\mathbb C}$ factors uniquely as $kb$ with $k\in K$
 and $b\in B_{\mathrm{Iw}}$. Since $G$ is non-compact, the Iwasawa
 decomposition is not global, and we use it only locally
 \cite{PS,DPW1998}: with the parameter $t$ restricted to a neighborhood of
 $0$, the multiplication map
\begin{equation}\label{eq:Iwasawa}
  \Lambda G_{\sigma}
 \times   \Lambda^{+}_{B_{\mathrm{Iw}}} G^{\mathbb C}_{\sigma}  \to
 \Lambda G^{\mathbb C}_{\sigma}, \quad (g, g_+) \mapsto g g_+
\end{equation}
 is a real analytic diffeomorphism between neighborhoods of the identity.
 Near a real reference loop $H_*$, we factor $H_*^{-1}H$ and multiply its
 real factor on the left by $H_*$.

 A \emph{holomorphic potential} is a $1$-form
\begin{equation}\label{eq:holo}
 \eta = \sum_{i=-1}^{\infty}\lambda^i\eta_i,\qquad
 \eta_{-1}=\begin{pmatrix}0&B^\sharp\\B&0\end{pmatrix}dz,
 \qquad B^TB=\vartheta J_2,\quad
 J_2 = \begin{pmatrix} 1 & 1 \\ 1 & 1 \end{pmatrix},
\end{equation}
 on a simply connected domain, where $B^{\sharp}= \di (1, -1) B^T$,
 $\vartheta$ is a holomorphic function, and each $\eta_i$ is a holomorphic
 matrix-valued $1$-form with values in $\mathfrak k^{\C}$ for even $i$ and in
 $\mathfrak p^{\C}$ for odd $i$; the series converges locally in the Wiener
 norm. Solve $dF_{\mathrm{hol}}=F_{\mathrm{hol}}\eta$ with
 $F_{\mathrm{hol}}(z_*,\lambda)=I$, and factor $F_{\mathrm{hol}}=FW_+$ by
 \eqref{eq:Iwasawa} wherever this is possible.

\noindent\textbf{Reconstruction.}
If $F_0\in G$ is a prescribed initial frame, set
$F_{\mathrm{geom}}=F_0F(z,1)$ and denote its first two columns by $X^+$
and $X^-$. In the convention \eqref{eq:P12},
\begin{equation}\label{eq:reconstruction}
 Y=\frac{X^+-X^-}{\sqrt2},\qquad
 \widehat Y=\frac{X^++X^-}{\sqrt2},\qquad y=[Y].
\end{equation}
These lifts satisfy $\langle Y,Y\rangle=\langle\widehat Y,\widehat Y\rangle=0$
and $\langle Y,\widehat Y\rangle=-1$. Writing $Y=(Y^0,\mathbf Y)$,
the spherical representative is $\mathbf Y/Y^0$.
Left multiplication by $F_0$ acts on the reconstructed surface by a
M\"obius transformation. The family $F_0F(z,\lambda)$ need not lie in
$\Lambda G_\sigma$ when $F_0\notin K$; only $F(z,\lambda)$ is a twisted loop.

\begin{Theorem}[{\cite{Helein}, \cite[Theorems 7.6 and 7.10]{BW}}]\label{thm:DPW}
On each connected open set where $\eta$ is regular and the local
factorization $F_{\mathrm{hol}}=FW_+$ exists, $F^{-1}dF$ has the form
\eqref{eq:familyflat}, and $[X^+\wedge X^-]$ is a conformal harmonic map
into $\Gr$. Where $y=[Y]$ is immersed, it is a conformal Willmore
immersion with conformal harmonic $\LL$-lift $[Y\wedge\widehat Y]$.
\end{Theorem}

\begin{Proposition}\label{prop:immersion}
In the setting of Theorem~{\rm\ref{thm:DPW}}, write $B=(b_1\ b_2)$ and
$q=B(1,-1)^T=b_1-b_2$. Then the following statements hold$:$
\begin{enumerate}
\item Write $W_+|_{\lambda=0}=\operatorname{diag}(P,Q)$. Then the lower
left block of the $\lambda^{-1}$-coefficient of $F^{-1}dF$ is
$\widetilde B=QBP^{-1}$, and
$\widetilde B^T\widetilde B=\widetilde\vartheta J_2$ for a scalar
function $\widetilde\vartheta$.
\item The map $y$ is immersed exactly where $q\ne0$.
\item If $q\equiv0$, then $y$ is constant. Otherwise, the points where $y$
is not immersed are the common zeros of the components of $q$, and they
are isolated.
\end{enumerate}
\end{Proposition}
\begin{proof}
Here $P\in\mathrm{SO}(1,1,\C)$ and $Q\in\mathrm{SO}(n,\C)$.
The identity
$F^{-1}dF=W_+\eta W_+^{-1}-dW_+W_+^{-1}$ shows that the lower
block of its $\lambda^{-1}$-coefficient is
$\widetilde B=QBP^{-1}$. Thus
\[
 \widetilde B^T\widetilde B
 =P^{-T}(B^TB)P^{-1}=\widetilde\vartheta J_2
\]
for a scalar function $\widetilde\vartheta$, since $P$ preserves each null
line in $\C^{1,1}$.
Put $e_-=(1,-1)^T$, so that $q=Be_-$.
There is a nowhere-zero scalar function $a$ such that
$P^{-1}e_-=ae_-$, whence $\widetilde q:=\widetilde Be_-=aQq$.
For the lift $Y$ in \eqref{eq:reconstruction}, its derivative modulo $Y$ has
components $\widetilde q/\sqrt2$ in the last $n$ columns of the real
frame. Consequently,
\[
 \langle Y_z,Y_z\rangle=\tfrac12\widetilde q^T\widetilde q=0,
 \qquad
 \langle Y_z,Y_{\bar z}\rangle
 =\tfrac12\widetilde q^T\overline{\widetilde q}.
\]
Hence $[Y]$ is immersed exactly where $q\ne0$.

If $q\equiv0$, both derivatives of $Y$ are proportional to $Y$, so
$[Y]$ is constant. Otherwise, $q$ is holomorphic and not identically
zero, so the common zeros of its components are isolated.
\end{proof}

\begin{Remark}\label{rm:potential}
\mbox{}
\begin{enumerate}
\item We use the initial value $I$ for the equations $dF_{\mathrm{hol}}=F_{\mathrm{hol}}\eta$
throughout, and prescribe the geometric initial frame $F_0$ only after the
factorization, as in \eqref{eq:reconstruction}.

\item The \emph{boundary potential} \cite{BW}. Let $\alpha=F^{-1}dF$ be the
Maurer--Cartan form of the adapted frame, with blocks $A$, $B$, $C$ as in
\eqref{eq:alphaprime}, and restrict it to an interval $I$ of the real axis.
Assume that its coefficients along $I$ are real analytic. Since
$dz=d\bar z=du$ on $I$, the $\mathfrak k$-part of $\alpha|_I$ is
$\operatorname{diag}(2\Re A,2\Re C)\,du$. Let $\mathcal A$, $\mathcal C$ and
$\mathcal B$ denote the holomorphic extensions of $2\Re A|_I$, $2\Re C|_I$ and
$B|_I$ to a conjugation-invariant neighborhood of $I$, and put
$\mathcal B^*(z) = \overline{\mathcal B(\bar z)}$. Then
\[
 \eta =
 \begin{pmatrix} \mathcal A & \lambda^{-1}  \mathcal B^{\sharp} + \lambda (\mathcal B^{*})^{\sharp}\\ \lambda^{-1} \mathcal B +
 \lambda \mathcal B^{*}& \mathcal C \end{pmatrix} dz
\]
is a holomorphic potential with
$\eta (\lambda, z) = \overline{\eta (1/ \bar \lambda, \bar z)}$ and
$\eta|_I=\alpha^\lambda|_I$.
If $F_{\rm geom}$ denotes the prescribed geometric frame and
$F_0=F_{\rm geom}(u_0)$, the solution of
$dF_{\mathrm{hol}}=F_{\mathrm{hol}}\eta$ with initial value $I$ satisfies
$F_{\mathrm{hol}}(u,1)=F_0^{-1}F_{\rm geom}(u)$ for $u\in I$. It is a real
twisted loop along $I$, so its Iwasawa factorization there has $W_+=I$,
and $F_0F(u,1)=F_{\rm geom}(u)$ for $u\in I$. This is the basis of the
Bj\"orling construction in Section~\ref{sbsc:Bjorling}.
\end{enumerate}
\end{Remark}

\section*{Acknowledgments}

The authors thank David Brander for helpful discussions and comments
on an earlier version of this manuscript.

\section*{Declarations}

\noindent\textbf{Competing interests.} The authors have no competing
interests to declare.

\noindent\textbf{Data availability.} The code and numerical data used for
the figures and for the numerical checks in Remark~\ref{rm:shooting} are
available from the authors upon request.

\section*{Disclosure of AI assistance}

During the revision, S.~Kobayashi used OpenAI's ChatGPT and Anthropic's
Claude beyond language editing: for discussing mathematical arguments and corrections, symbolic
and numerical checks, literature searches, numerical code and figures, and
drafting, editing and \LaTeX\ preparation. The original manuscript
predates this use. The figures plot numerical DPW reconstructions computed
with this code; they are not images generated from text prompts. The code
and data are available from the authors upon request. AI output is not
regarded as independent mathematical verification, and the authors take
full responsibility for the arguments, computations, references and
presentation.

\bibliographystyle{plain}
\bibliography{KW-Bjorling-2026-11-13}
\end{document}